\documentclass[11pt,oneside,reqno]{amsart}
\usepackage{amsmath, amssymb, amsthm}
\usepackage{url}
\usepackage{mathrsfs}
\usepackage[ansinew]{inputenc}
\usepackage[breaklinks]{hyperref}
\usepackage{comment}
\usepackage{multirow}

\allowdisplaybreaks

\renewcommand{\Re}{\operatorname{Re}}

\renewcommand{\a}{\alpha}
\renewcommand{\b}{\beta}

\renewcommand{\k}{\mathbb{K}}

\renewcommand{\(}{\left\(}
\renewcommand{\)}{\right\)}
\renewcommand{\[}{\left\[}
\renewcommand{\]}{\right\]}
\newtheorem{remark}[]{Remark}
\numberwithin{equation}{section}
\theoremstyle{plain}
\newtheorem{theorem}{Theorem}[section]
\newtheorem{lemma}[theorem]{Lemma}
\newcommand{\sm}{\left(\begin{smallmatrix}}
	\newcommand{\esm}{\end{smallmatrix}\right)}

\newtheorem{corollary}[theorem]{Corollary}
\newtheorem{proposition}[theorem]{Proposition}

\makeatletter
\def\proof{\@ifnextchar[{\@oproof}{\@nproof}}
\def\@oproof[#1][#2]{\trivlist\item[\hskip\labelsep\textit{#2 \textbf{Proof of}\
		#1.}~]\ignorespaces}
\def\@nproof{\trivlist\item[\hskip\labelsep\textit{Proof.}~]\ignorespaces}

\makeatother

\usepackage{color}
\usepackage{amsmath}

\definecolor{blue}{rgb}{0,0,1}
\definecolor{red}{rgb}{1,0,0}
\definecolor{green}{rgb}{0,.6,.2}
\definecolor{purple}{rgb}{1,0,1}

\long\def\red#1\endred{{\color{red}#1}}
\long\def\blue#1\endblue{{\color{blue}#1}}
\long\def\purple#1\endpurple{{\color{purple}#1}}
\long\def\green#1\endgreen{{\color{green}#1}}

\usepackage[
left=1in,
right=1in,
top=1in,
bottom=1in,
headheight=14pt,
headsep=0.25in,
footskip=0.5in
]{geometry}

\begin{document}
	\title[A General Lambert-type series for  number fields and it's  Applications]{A General Lambert-type series for  number fields and it's  Applications}
	\author{Yashovardhan Singh Gautam}
	\address{Department of Mathematics, Indian Institute of Technology, Roorkee-247667, Uttarakhand, India}
	\email{yashovardhan$\_$sg@ma.iitr.ac.in}
%
%
%
%
%



	\subjclass[2020]{Primary 11M06 Secondary 11M99, 33E20}
	\keywords{Dedekind zeta function, Riemann zeta function, odd zeta values, Euler's formula,   transcendence}
	\maketitle
	\pagenumbering{arabic}
	\pagestyle{headings}
	\begin{abstract}

	In this paper, we define an analogue Lambert series for a  general number field $\k$, which encompasses several important applications, including the Ramanujan-type transformation formula for $\zeta_\k^2(2m+1)$. Moreover, this study shows how these formulas lead us to  closed-form results for several infinite series involving the non-trivial zeros of the Dedekind  zeta function for a particular number field $\k$.
	\end{abstract}

	\maketitle

	\section{Introduction and Motivation}
	The Riemann zeta function $\zeta(s)$ is one of the most important functions in analytic number theory. It has a natural extension in arbitrary number field, known as Dedekind zeta function. Consider an arbitrary  number field $\mathbb{K}$ possessing an extension degree $d = [\mathbb{K}:\mathbb{Q}]$ and a signature $(r_1, r_2)$ that satisfies $d = r_1 + 2r_2$. Let $D_{\mathbb{K}}$ denote the absolute discriminant of this field, and let $\mathcal{O}_{\mathbb{K}}$ represent its ring of integers. The fundamental arithmetic structure of $\mathbb{K}$ is analytically captured for complex values $\operatorname{Re}(s) > 1$ by the following Dirichlet series:
	\begin{equation*}
		\zeta_{\mathbb{K}}(s) := \sum_{0 \neq \mathfrak{a} \subset \mathcal{O}_{\mathbb{K}}} \frac{1}{\mathfrak{N}(\mathfrak{a})^s},
	\end{equation*}
	where the summation runs over all non-zero integral ideals $\mathfrak{a}$, and $\mathfrak{N}(\mathfrak{a})$ stands for the absolute ideal norm.
	By letting $V_{\mathbb{K}}(m)$ denote the number of non-zero integral ideals in $\mathcal{O}_{\mathbb{K}}$ having norm exactly $m$, the Dedekind zeta function can be expressed as an ordinary Dirichlet series $$\zeta_{\mathbb{K}}(s) = \sum_{j=1}^{\infty} \frac{V_{\mathbb{K}}(j)}{ j^{s}},\qquad\left(\Re(s)>1\right).$$
	
	A fundamental result in the theory of the Riemann zeta function is Euler's formula at positive even integers \cite[p.~266]{apostal}, namely
	\begin{align}\label{zeta(2m)}
		\zeta(2m)=\frac{(-1)^{m+1}(2\pi)^{2m}}{2(2m)!}B_{2m},
		\qquad m\in\mathbb{N},
	\end{align}
	where $B_{2n}$ are the Bernoulli numbers. Generalizing Euler's formula \eqref{zeta(2m)}, Klingen \cite{klingen} and Siegel \cite{siegel} established that for any totally real number field $\mathbb{K}$ of degree $d$, the Dedekind zeta function at positive even integers evaluates to
	\begin{equation*}
		\zeta_{\mathbb{K}}(2m) = \frac{q_m \pi^{2md}}{\sqrt{D_{\mathbb{K}}}},
	\end{equation*}
	where $q_m$ is a non-zero rational number. Furthermore, Zagier \cite{zagier1} gave explicit closed-form formula for $\zeta_{\mathbb{K}}(2)$ over an arbitrary number field.
	
	The Dedekind zeta function has an analytic continuation to the entire complex plane with a simple pole at $s=1$. The residue at this pole is
	\begin{equation*}
		H = \frac{2^{r_1}(2\pi)^{r_2} h R}{w \sqrt{D_{\mathbb{K}}}},
	\end{equation*}
	where $h$ is the class number of the field, $R$ is the regulator, and $w$ represents the number of roots of unity contained within $\mathbb{K}$. The Dedekind zeta function admits a meromorphic continuation
	to the entire complex plane, with a unique simple pole at
	$s=1$, and satisfies the following functional equation \cite[p.~ 254-255]{slang}:
	\begin{align}\label{dedakind functional}
		\zeta_{\mathbb{K}}(s)
		=
		D_{\mathbb{K}}^{\frac{1}{2}-s}
		2^{ds-r_2}
		\pi^{ds-r_1-r_2}
		\frac{\Gamma(1-s)^{r_1+r_2}}{\Gamma(s)^{r_2}}
		\sin\left(\frac{\pi s}{2}\right)^{r_1}
		\zeta_{\mathbb{K}}(1-s).
	\end{align}
	
	Despite these results at even integers, the values of $\zeta_{\mathbb K}(2m+1)$ have remained difficult to understand. A  gap in the literature was whether the Dedekind zeta function admits an analogue of Ramanujan's formula \eqref{ramanujan formula} for odd  integers. Bridging this gap, Banerjee, Gupta, and Kumar \cite{bgk} recently answered this question in the affirmative by stating a Ramanujan-type formula for $\zeta_{\mathbb K}(2m+1)$ for an arbitrary number field (also see \cite{bansalMaji}). To state their theorem, we need the generalized Lambert kernel, involving Meijer $G$-function defined in  \eqref{meijerG}, $\Omega_{\mathbb{K}}(x)$\cite[Equation (1.8)]{bgk} by,
	\begin{equation}\label{omega k}
		\Omega_{\mathbb{K}}(x) := \frac{2^{1-r_1-r_2}}{\pi^{1-\frac{r_1}{2}}} \sum_{j=1}^{\infty} V_{\mathbb{K}}(j) G_{0, 2d}^{d+1, 0} \left( \begin{matrix} - \\ (0)_{r_1+r_2}, (\frac{1}{2})_{r_2+1}; (\frac{1}{2})_{r_1+r_2-1}, (0)_{r_2} \end{matrix} \Bigg| \frac{x^2 j^2}{4^d} \right). 
	\end{equation}
	We are now ready to state the Ramanujan-type formula for $\zeta_\mathbb{K}(2m+1)$ by Banerjee, Gupta, and Kumar \cite{bgk}. Let $\mathbb{K}$ be an arbitrary number field. For any non-zero integer $m$ and any complex numbers $\alpha, \beta$ with $\operatorname{Re}(\alpha),\  \operatorname{Re}(\beta)>0$ such that $\alpha\beta = \pi^{2d}$, and take $\mathcal{C}_{\mathbb{K}} = \frac{2^{r_1-1}(2\pi)^{r_2}}{\sqrt{D_{\mathbb{K}}}}$, the following identity holds:
	\begin{align}\label{zeta odd k}
		&\alpha^{-m} \left\{ \frac{H}{2}\zeta_{\mathbb{K}}(2m+1) + \mathcal{C}_{\mathbb{K}} \sum_{n=1}^{\infty} \frac{V_{\mathbb{K}}(n)}{n^{2m+1}} \Omega_{\mathbb{K}}\left( \frac{2^d n \alpha}{D_{\mathbb{K}}} \right) \right\} \nonumber \\
		&= (-\beta)^{-m} \left\{ \frac{H}{2}\zeta_{\mathbb{K}}(2m+1) + \mathcal{C}_{\mathbb{K}} \sum_{n=1}^{\infty} \frac{V_{\mathbb{K}}(n)}{n^{2m+1}} \Omega_{\mathbb{K}}\left( \frac{2^d n \beta}{D_{\mathbb{K}}} \right) \right\} \nonumber \\
		&\quad + \frac{1}{\pi^{(2m+1)d+1}} \sum_{j=0}^{m+1} (-1)^{m+j} \zeta_{\mathbb{K}}(2j)\zeta_{\mathbb{K}}(2m-2j+2)\alpha^{m+1-j}\beta^j,
	\end{align}
	Using the fact that, $\mathbb{K}=\mathbb{Q}$, $\Omega_{\mathbb{K}}(x)$ becomes $\frac{1}{e^x-1}$. So for the rational number field the equation \eqref{zeta odd k} with \eqref{zeta(2m)} gives the Ramanujan's famous formula for the odd zeta values $\zeta(2m+1)$ \cite[p.~275-276]{berndt nb}. Specifically, for $\Re(\alpha),\Re(\beta)>0$ satisfying $\alpha\beta=\pi^2$,
	and for any nonzero integer $m\in\mathbb{Z}$ :
	\begin{align}\label{ramanujan formula}
		\a^{-m}\left\{\frac{1}{2}\zeta(2m+1)+\sum_{n=1}^{\infty}\frac{n^{-2m-1}}{e^{2n\alpha}-1}\right\}
		&=(-\b)^{-m}\left\{\frac{1}{2}\zeta(2m+1)+\sum_{n=1}^{\infty}\frac{n^{-2m-1}}{e^{2n\beta}-1}\right\}\nonumber\\
		&\qquad-2^{2m}\sum_{j=0}^{m+1}(-1)^j\frac{B_{2j}B_{2m-2j+2}}{(2j)!(2m-2j+2)!}\alpha^{m+1-j}\beta^j.
	\end{align}
	The structural profundity of the relation \eqref{ramanujan formula} lies in its ability to elegantly capture the modular inversion symmetry, $z \mapsto -1/z$, inherent to even-weight Eisenstein series over SL$_2(\mathbb{Z})$. Furthermore, it simultaneously characterizes the corresponding Eichler integrals. Beyond its theoretical elegance, this structural framework has unexpectedly yielded analytical tools for algorithm analysis within theoretical computer science \cite{app}. For an extensive historical overview and a beautifully detailed exposition of these ongoing developments, we refer the reader to the exquisite survey article by  Dixit \cite{dixitsurvey}.

	Euler's formula \eqref{zeta(2m)} provides explicit evaluations of the even zeta values, and consequently formulas for their higher powers may be obtained without difficulty. The situation for odd zeta values is quite different. Although Ramanujan's celebrated formula \eqref{ramanujan formula} is a beautiful transformation formula, simply squaring that identity leads to a complicated expression for $\zeta^2(2m+1)$ with little apparent structure. It is therefore natural to ask whether there exists a transformation formula for $\zeta^2(2m+1)$ that mirrors the elegance and symmetry of Ramanujan's original identity. Recently,  Dixit and Gupta \cite[Theorem 2.1]{dixitgupta2} provided an affirmative answer by establishing a beautiful analogue to Ramanujan's identity for the squares of the odd zeta values.
	
	Let $m$ be a non-zero integer. For any $\alpha, \beta >0$ satisfying $\alpha \beta = \pi^2$,
	\begin{align}\label{zetasquaredeqn z=0}
		&(\alpha^2)^{-m} \Bigg \{ \zeta^{2}(2m+1)\left(\gamma + \log\left(\frac{\alpha}{\pi}\right)- \frac{\zeta'(2m+1)}{\zeta(2m+1)}\right)+\sum_{n=1}^{\infty} \frac{d(n)\Omega_{\alpha}(n)}{n^{2m+1}} \Bigg \}\nonumber\\
		&=(-\beta^2)^{-m} \Bigg \{ \zeta^{2}(2m+1)\left(\gamma + \log\left(\frac{\beta}{\pi}\right) - \frac{\zeta'(2m+1)}{\zeta(2m+1)}\right)+\sum_{n=1}^{\infty} \frac{d(n)\Omega_{\beta}(n)}{n^{2m+1}} \Bigg \} \nonumber\\
		& \quad - \pi 2^{4m}\sum_{j=0}^{m+1}\frac{(-1)^{j}B^2_{2j}B^2_{2m+2-2j}}{((2j)!)^2((2m+2-2j)!)^2}(\alpha^{2})^{j}
		(\beta^{2})^{m+1-j},
	\end{align}
	where 
	\begin{equation}\label{omega}
		\Omega_{\rho}(x):=2\sum_{j=1}^{\infty} d(j)\left(K_{0}(4\rho e^{\frac{\pi i}{4}}\sqrt{jx})+K_{0}(4\rho e^{-\frac{\pi i}{4}}\sqrt{jx})\right)\qquad \left(\rho>0\right),
	\end{equation}
		where $K_{z}(x)$ is the modified Bessel function of the second kind of order $z$ \cite[p.~78]{watson-1944a},  and $d(n)=\sum_{d|n}1$.
		
Koshliakov also studied a special case of $	\Omega_{\rho}(x)$ and showed that $	\Omega_{\pi}(x)$ satisfies a relation \cite[Equation 5]{koshlyakov1}, namely,
	\begin{equation}\label{Omega2}
		\Omega_\pi(x) = - \gamma - \frac{1}{2} \log x - \frac{1}{4 \pi x} +
		\frac{x}{\pi} \sum_{j=1}^{\infty} \frac{d(j)}{x^{2} + j^{2}},
	\end{equation}
	where $\gamma$ denotes Euler's constant, and $\Re(x)>0$. In Section~\ref{proof}, we provide a generalization of  $\Omega_{\rho}(x)$ for the arbitrary number field in the manner of Koshliakov, given in \eqref{omega kk}.

	Motivated by the work of Dixit and Gupta \cite{dixitgupta2} for the Ramanujan-type  modular relation for the square of odd zeta values, the natural question is to ask about the similar type of modular relation for the case of square of odd Dedekind zeta values for arbitrary number field  $\k$. To the best of our knowledge, the corresponding results for the  $\zeta_\mathbb{K}^2(2m+1)$ have not yet been known.

	The aim of this work is not merely to obtain Ramanujan-type transformation formulas for $\zeta_\k^2(2m+1)$, but also to study their further applications. In particular, we aim to explore how these transformation formulas can be used to study infinite series involving the non-trivial zeros of the Dedekind zeta function. 	An important feature of these identities is that the infinite series involving the non-trivial zeros of Dedekind zeta function are exactly equal to zero for specific  number field $\k$. Apart from these identities, we also present a class of interesting identities for a specific  number field $\k$.   These identities differ from the classical ones, as they come naturally from our generalization for other particular number fields other than $\k=\mathbb{Q}$. These identities are obtained by expressing the  generalized infinite Lambert-type series of \eqref{omega z} for the general case of  number field $\k$ which  naturally involves the Meijer G-function.

	We now present one of the main results of this work, the Ramanujan-type transformation formula for $\zeta_\mathbb{K}^2(2m+1)$ for arbitrary number field $\mathbb{K}$, which leads us to several further interesting consequences. 
	Specifically, for $\alpha,\beta>0$ satisfying $\alpha\beta=\pi^{2d}$  and any nonzero integer $m$, we have
	\begin{align}\label{zetasquare K z=0}
		(\alpha^2)^{-m}&\left\lbrace H\zeta_\mathbb{K}^2(2m+1)\left(\gamma_0(\mathbb{K})+H\log\frac{\alpha}{\pi^d}-H\frac{\zeta_\mathbb{K}'(2m+1)}{\zeta_\mathbb{K}(2m+1)}
		\right)+\sum_{n=1}^{\infty}\frac{d_\mathbb{K}(n)\Omega_{\mathbb{K}}^\alpha(n)}{n^{2m+1}}\right\rbrace\nonumber \\
		&= (-\beta^2)^{-m}\left\lbrace H\zeta_\mathbb{K}^2(2m+1)\left(\gamma_0(\mathbb{K})+H\log\frac{\beta}{\pi^d}-H\frac{\zeta_\mathbb{K}'(2m+1)}{\zeta_\mathbb{K}(2m+1)}
		\right)+\sum_{n=1}^{\infty}\frac{d_\mathbb{K}(n)\Omega_{\mathbb{K}}^\beta(n)}{n^{2m+1}}\right\rbrace\nonumber \\
		&\hspace{3cm}	-	\pi^{-2md -1 }\sum_{k=0}^{m+1}\left(-1\right)^{k}\zeta_{\mathbb{K}}^2(2 + 2m - 2k )\zeta_{\mathbb{K}}^2(2k)\left(\frac{\alpha}{\beta}\right)^{2k - m - 1},
	\end{align}
	here, $\Omega_\k^\alpha(n)$ denotes the function defined in \eqref{omega_k square} for $z=0$, and $d_\k(n)=\sum_{d|n}V_\mathbb{K}\left(\frac{n}{d}\right)V_\mathbb{K}(d)$.
	
	The above transformation formula admits several interesting 
	consequences, yielding a number of beautiful closed-form 
	evaluations of infinite series as a special cases. In particular, For $m\geq1$ and $\alpha\beta=\pi^{2d}$ the \eqref{zetasquare K z=0} gives the following 
	identity for any number field $\k$ that is not totally real, we have
	
	\begin{align}\label{a1}
		(\alpha^2)^{m+1}\sum_{j=1}^\infty\frac{d_\k(j)\Omega_\k^\alpha(j)}{j^{-2m-1}}=(-\beta^2)^{m+1} \sum_{j=1}^\infty\frac{d_\k(j)\Omega_\k^\beta(j)}{j^{-2m-1}}.	 
	\end{align}
	and
	\begin{align}\label{a2}
		\sum_{j=1}^\infty\frac{d_\k(j)\Omega_\k^{\pi^d}(j)}{j^{-2m-1}}=0.
	\end{align}
 
	Furthermore, for any number field $\k$ that is not totally real then for non-trivial zero  $z=\omega$ of $\zeta_{\mathbb{K}}(s)$, we get
	\begin{align}\label{cork1}
		\sum_{n=1}^{\infty}
		\sigma_{\mathbb{K},-\omega}(n)
		n^{1+\frac{\omega}{2}}
		\Lambda_\mathbb{K}^{+}(n,\omega)
		=0,
	\end{align}
	where $\sigma_{\k,z}(n)=\sum_{d|n}V_\mathbb{K}\left(\frac{n}{d}\right)V_\mathbb{K}(d)\, d^{z}.
	$ The above examples represent only a few consequences of 
	\eqref{zetasquare K z=0}, which also gives Ramanujan's 
	formula for $\zeta^2(2m+1)$, given in 
	\eqref{zetasquaredeqn z=0}, as a special case. We further see several closed-form evaluations of infinite series by   the above identity for $\zeta_\k^2(2m+1)$ and the transformation formula \eqref{main eqn K z}.

	\section{General transformation over number field $\k$}\label{proof}
	
		The formula \eqref{zetasquaredeqn z=0} is actually a special case of a more general theorem. To get this result, Dixit and Gupta \cite[Theorem 4.2]{dixitgupta2} first generalized the function  $\Omega_{\rho}(x)$  using a parameter $z$ as given by
	\begin{align}\label{omega z}
		\Omega_{\rho}(x,z):=2\sum_{j=1}^{\infty} \sigma_{-z}(j)j^{\frac{z}{2}}\left(e^{\pi i z/4}K_{z}\left(4 \rho e^{\frac{\pi i}{4}}\sqrt{j x}\right)+e^{-\pi i z/4}K_{z}\left(4 \rho{e^{-\frac{\pi i}{4}}} \sqrt{j x}\right)\right).
	\end{align}

	To establish \eqref{zetasquaredeqn z=0} for $\zeta_\mathbb{K}^2(2m+1)$, it is sufficient to get the general identity \eqref{zetasquareeqn z} for any number field $\k$, i.e., if we have the a generalized  transformation formula for  $\zeta_\mathbb{K}^2(2m+1)$ over a parameter $z$, then \eqref{zetasquare K z=0} follows from it as a special case. To that end, the first step is to identify the infinite series over arbitrary number field $\k$ corresponding to
	\begin{align}\label{lambert square}
		\sum_{n=1}^{\infty}\frac{\sigma_{z}(n)n^{-z/2}\Omega_{\beta}(n,-z)}{n^{2m+1}}.
	\end{align}
	
	To do that, we next present an analogue of  $\Omega_{\rho}(x,z)$ for the general number field $\k$. Therefore, the function  $\Omega^\rho_\mathbb{K}(x,z)$ is defined by:
	\begin{align}
		\label{omega_k square}
		\Omega^\rho_\mathbb{K}(x,z)
		&:=\frac{\pi^{d-1}}{D_\mathbb{K}}
		\sum_{j=1}^{\infty}
		\frac{\sigma_{\k,-z}(j)}{j^{-\frac{z}{2}}}
		G_{0,4d}^{2d+1,0}
		\left(
		\frac{x^2\rho^4j^2}{D_\mathbb{K}^4}
		\,\middle\vert\,
		\begin{matrix}
			-\\[3pt]
			\begin{aligned}
				&\left(\tfrac{z}{4}\right)_{r_1+r_2},
				\left(\tfrac{z}{4}+\tfrac{1}{2}\right)_{r_2+1},\left(-\tfrac{z}{4}\right)_{r_1+r_2},
				\left(\tfrac{1}{2}-\tfrac{z}{4}\right)_{r_2};\\[3pt]
				&\left(\tfrac{1}{2}+\tfrac{z}{4}\right)_{r_1+r_2-1},
				\left(\tfrac{z}{4}\right)_{r_2},\left(\tfrac{1}{2}-\tfrac{z}{4}\right)_{r_1+r_2},
				\left(-\tfrac{z}{4}\right)_{r_2}
			\end{aligned}
		\end{matrix}
		\right).
	\end{align}
	The convergence of the infinite series is shown below in the  proof of the Theorem \ref{main eqn K z}. 
	
	With the established requisite notations,
	we  state our first main theorem.
	\begin{theorem}\label{main theorem K z}
		Let $\k$ be an arbitrary number field and $\alpha,\ \beta>0$ with $\alpha \beta=\pi^{2d}$, and define $\mathfrak{D}:=\{0,\pm 2m\}\cup\{2\ell+1\}_{\ell=-\infty}^{\infty}$. Then for $z \in \mathbb{C}\backslash\mathfrak{D}$, we have
		\begin{align}\label{main eqn K z}
			&\mathfrak{K}_\mathbb{K}^\alpha(m,z)-(-1)^{-m}\mathfrak{K}_\mathbb{K}^\beta(m,-z)\nonumber \\
			&=-	\pi^{-2md -1 }\sum_{k=0}^{m+1}\left(-1\right)^{k}\zeta_{\mathbb{K}}(2 + 2m - 2k - z)\zeta_{\mathbb{K}}(2m-2k+2)\zeta_{\mathbb{K}}(2k+z)\zeta_{\mathbb{K}}(2k) \left(\frac{\alpha}{\beta}\right)^{2k - m - 1 + \frac{z}{2}},
		\end{align}
		where,
		\begin{align*}
			&\mathfrak{K}_\mathbb{K}^\delta(m,z): =(\delta^2)^{-m}\left\{\frac{H}{2}\zeta_{\mathbb{K}}(2m+1) \left(   
			\left(\frac{\delta}{\pi^{d}}\right)^{-z}\frac{\zeta_{\mathbb{K}}(1-z)\zeta_{\mathbb{K}}(1+2m+z)}{\cos\frac{\pi z}{2}}\right.\right.\nonumber\\
			&\left.\left.\hspace{4cm}+\left(\frac{\delta}{\pi^{d}}\right)^{z}\zeta_{\mathbb{K}}(1+z)\zeta_{\mathbb{K}}(1+2m-z)
			\right) +\sum_{n=1}^{\infty}\frac{\sigma_{\k,-z}(n)n^{\frac{z}{2}} \Omega_{\mathbb{K}}^\delta(n,z)}{n^{2m+1}}\right\}.
		\end{align*}
		 
	\end{theorem}
 
	\begin{remark}
		The transformation formula obtained in Theorem \ref{main theorem K z}, encompasses a broad range of identities, yielding a collection of formulas as the number field $\mathbb{K}$ varies. We now present below several further results arising  from \eqref{main eqn K z}.
	\end{remark}
		\begin{theorem}\label{zetasquare thm k z=0}
		The Ramanujan type formula formula for $\zeta_\k^2(2m+1)$  in \eqref{zetasquare K z=0}, holds true.
	\end{theorem}
	\begin{corollary}\label{zetasquare thm k=Qz=0}
		The Ramanujan type formula formula for $\zeta ^2(2m+1)$ as sated in \eqref{zetasquaredeqn z=0}, holds true.
	\end{corollary} 
	
		\begin{theorem}\label{thm k z=0, k}
		For $m\in\mathbb{Z}/ \{-1\}$ and arbitrary number field $\k$,
		
		\begin{align*}
			\sum_{n=1}^{\infty}&\frac{d_\mathbb{K}(n)\Omega_{\mathbb{K}}^
				{\pi^d}(n)}{n^{4m+3}}=-H\zeta_\mathbb{K}^2(4m+3)\left(\gamma_0(\mathbb{K}) -H\frac{\zeta_\mathbb{K}'(4m+3)}{\zeta_\mathbb{K}(4m+3)}
			\right)\nonumber\\
			&\hspace{4cm}	-	\frac{1}{2\pi}\sum_{k=0}^{2m+2}\left(-1\right)^{k}\zeta_{\mathbb{K}}^2(4+4m - 2k )\zeta_{\mathbb{K}}^2(2k)\left(\frac{\alpha}{\beta}\right)^{2k - 2m - 2} .
		\end{align*}	
	\end{theorem}
		\begin{theorem}\label{c1}
		For any number field $\k$, $m\geq1$, and $\alpha\beta=\pi^{2d}$, we have
		\begin{align*}
			&(\alpha^2)^{m+1}\left\lbrace\sum_{n=1}^{\infty}\frac{d_\mathbb{K}(n)\Omega_{\mathbb{K}}^\alpha(n)}{n^{-2m-1}}+H\zeta_\mathbb{K}^2(-2m-1)\left(\gamma_0(\mathbb{K})+H\log\frac{\alpha}{\pi^d}-H\frac{\zeta_\mathbb{K}'(-2m-1)}{\zeta_\mathbb{K}(-2m-1)}
			\right)\right\rbrace\nonumber \\
			&= (-\beta^2)^{m+1}\left\lbrace\sum_{n=1}^{\infty}\frac{d_\mathbb{K}(n)\Omega_{\mathbb{K}}^\beta(n)}{n^{-2m-1}}+H\zeta_\mathbb{K}^2(-2m-1)\left(\gamma_0(\mathbb{K})+H\log\frac{\beta}{\pi^d}-H\frac{\zeta_\mathbb{K}'(-2m-1)}{\zeta_\mathbb{K}(-2m-1)}
			\right)\right\rbrace.
		\end{align*}
		
	\end{theorem}

	For any number field $\k$ that is not totally real in Theorem \ref{c1}, we get the following elegant symmetric relation:
	\begin{theorem}\label{cc2}
		Let $\k$ is not a totally real number field and $m\geq1$ with $\alpha\beta=\pi^{2d}$, we get
		\begin{align*} 
			(\alpha^2)^{m+1}\sum_{j=1}^\infty\frac{d_\k(j)\Omega_\k^\alpha(j)}{j^{-2m-1}}=(-\beta^2)^{m+1} \sum_{j=1}^\infty\frac{d_\k(j)\Omega_\k^\beta(j)}{j^{-2m-1}}.	 
		\end{align*}
	\end{theorem}

	Taking $\alpha=\beta=\pi^d$ and considering only even values of $m$ in Theorem \ref{c1}, we arrive at the following result:
	\begin{corollary}\label{cc3}
		For positive even integer $m$ and arbitrary number field $\k$, we have:
		\begin{align*}
			\sum_{j=1}^\infty\frac{d_\k(j)\Omega_\k^{\pi^d}(j)}{j^{-2m-1}}=-H\zeta_\mathbb{K}^2(-2m-1)\left(\gamma_0(\mathbb{K})-H\frac{\zeta_\mathbb{K}'(-2m-1)}{\zeta_\mathbb{K}(-2m-1)}\right),
		\end{align*}
		and for any not totally real number field $\k$,  the identity, stated in \eqref{a2}, holds.
	\end{corollary}
	 
	Taking $m=-1$ in \eqref{zetasquare K z=0}, we get the next result.
	\begin{theorem}\label{c5}
		Let $\k$ be arbitrary number field and $\alpha\beta=\pi^{2d}$, the following identity holds:
		\begin{align}
			&\alpha^2\left\{\sum_{n=1}^{\infty}\frac{d_\mathbb{K}(n)\Omega_{\mathbb{K}}^\alpha(n)}{n^{-1}}+H\zeta_\mathbb{K}^2(-1)\left(\gamma_0(\mathbb{K})+H\log\frac{\alpha}{\pi^d}-H\frac{\zeta_\mathbb{K}'(-1)}{\zeta_\mathbb{K}(-1)}
			\right)\right\}\nonumber\\
			&=-\beta^2\left\{\sum_{n=1}^{\infty}\frac{d_\mathbb{K}(n)\Omega_{\mathbb{K}}^\beta(n,0)}{n^{-1}}+H\zeta_\mathbb{K}^2(-1)\left(\gamma_0(\mathbb{K})+H\log\frac{\beta}{\pi^d}-H\frac{\zeta_\mathbb{K}'(-1)}{\zeta_\mathbb{K}(-1)}
			\right)\right\}  -\pi^{2d-1}\zeta_\mathbb{K}^4(0)\nonumber.
		\end{align}
		For any number field $\k$ that is neither totally real nor imaginary quadratic, we have
		\begin{align*}
			\alpha^2 \sum_{n=1}^{\infty}\frac{d_\mathbb{K}(n)\Omega_{\mathbb{K}}^\alpha(n)}{n^{-1}}+\beta^2\sum_{n=1}^{\infty}\frac{d_\mathbb{K}(n)\Omega_{\mathbb{K}}^\beta(n)}{n^{-1}}=0.
		\end{align*}
	\end{theorem}
	 
	By  taking $\alpha=\beta=\pi^d$  in Theorem \ref{c5}, we get the next result.
	\begin{corollary}\label{cc4}
		For any number field $\k$, we have
		\begin{align*}
			\sum_{n=1}^{\infty}nd_\mathbb{K}(n)\Omega_{\mathbb{K}}^{\pi^d}(n) =-H\zeta_\mathbb{K}^2(-1)\left(\gamma_0(\mathbb{K}) -H\frac{\zeta_\mathbb{K}'(-1)}{\zeta_\mathbb{K}(-1)}
			\right)  	-\frac{1}{2\pi}\zeta_\mathbb{K}^4(0),
		\end{align*}
		and for any number field $\k$ that is neither totally real nor imaginary quadratic, we have
		\begin{align*}
			\sum_{n=1}^{\infty}nd_\mathbb{K}(n)\Omega_{\mathbb{K}}^{\pi^d}(n)=0.
		\end{align*}
	\end{corollary}

		\begin{corollary}\label{main theorem rational field}
		Let $\alpha, \beta>0$  satisfy $\alpha \beta =\pi^2$. Then for $z \in \mathbb{C}\backslash\mathfrak{D}$, we get the following identity:
		\begin{align}\label{zetasquareeqn z}
			&\mathfrak{L}_m(\alpha,z)-(-1)^m\mathfrak{L}_m(\beta,-z)\nonumber\\
			&\quad= (-1)^m\pi 2^{2m}\sum_{j=0}^{m+1}\frac{(-1)^{j}B_{2j}B_{2m+2-2j}\hspace{1mm}\zeta(2m+2-2j-z)\zeta(2j+z)}{(2j)!(2m+2-2j)!} \Big( \frac{\alpha}{\beta}\Big)^{-1-m+2j+z/2},
		\end{align}
		where, 
		\begin{align*}
			\mathfrak{L}_m(\rho,z):=(\rho^2)^{-m}&\Bigg\{\frac{1}{2}\zeta(2m+1)\left(\Big( \frac{\rho}{\pi} \Big)^{z}\zeta(2m+1-z)\zeta(1+z)+\Big( \frac{\rho}{\pi} \Big)^{-z}\frac{\zeta(2m+1+z)\zeta(1-z)}{\cos\Big(\frac{\pi z}{2}\Big)}\right)\nonumber\\
			&\qquad+\sum_{n=1}^{\infty}\frac{\sigma_{-z}(n)n^{z/2}\Omega_{\rho}(n,z)}{n^{2m+1}} \Bigg\}.
		\end{align*}
	\end{corollary}

	\subsection{Explicit evaluations of families of  Infinite Series arising from the Transformation Formula of $\zeta_\k(s)$}
	
	We now turn our attention to some further consequences of Theorem \ref{main theorem K z} which provides a useful framework for establishing several interesting closed form evaluation of infinite series. We present some of these results below.
	 
	\begin{theorem}\label{t3}
		Let $m\in \mathbb{N}/\{1\}$, $\alpha,\beta>0$ and $\alpha \beta=\pi^{2d}$. Then for $z\in \mathbb{C}\setminus \mathfrak{D}$ and any number filed $\k$, the following identity holds:
		\begin{align*}
			\left(\alpha^2\right)^m&\sum_{n=1}^{\infty}\frac{\sigma_{\k,-z}(n)n^{\frac{z}{2}} \Omega_{\mathbb{K}}^\alpha(n,z)}{n^{1-2m}}- \left(-\beta^2\right)^m\sum_{n=1}^{\infty}\frac{\sigma_{\k,z}(n)n^{-\frac{z}{2}} \Omega_{\mathbb{K}}^\beta(n,-z)}{n^{1-2m}}\nonumber\\
			&=-\frac{H}{2}\zeta_{\mathbb{K}}(1-2m) \Bigg\{ \pi^{dz} \zeta_{\mathbb{K}}(1-z)\zeta_{\mathbb{K}}(1-2m+z) \left( \frac{\alpha^{2m-z}}{\cos\frac{\pi z}{2}} - (-1)^m \beta^{2m-z} \right)\nonumber \\
			&\qquad \qquad \quad + \pi^{-dz} \zeta_{\mathbb{K}}(1+z)\zeta_{\mathbb{K}}(1-2m-z) \left( \alpha^{2m+z} - \frac{(-1)^m \beta^{2m+z}}{\cos\frac{\pi z}{2}} \right) \Bigg\},
		\end{align*}
		and for any number field $\mathbb{K}$ that is not totally real, we get 
		\begin{align*}
			\left(\alpha^2\right)^m&\sum_{n=1}^{\infty}\frac{\sigma_{\k,-z}(n)n^{\frac{z}{2}} \Omega_{\mathbb{K}}^\alpha(n,z)}{n^{1-2m}}- \left(-\beta^2\right)^m\sum_{n=1}^{\infty}\frac{\sigma_{\k,z}(n)n^{-\frac{z}{2}} \Omega_{\mathbb{K}}^\beta(n,-z)}{n^{1-2m}}=0.
		\end{align*}
	\end{theorem}

	\begin{theorem}\label{z=-2m-1 thmp}
		For $\alpha,\beta>0$ and $\alpha\beta=\pi^{2d}$ with $m\in\mathbb{N}$, $m>1$, we get the following identity for the general number field $\k$
		\begin{align*} 
			\alpha^{2m}&\sum_{n=1}^{\infty}\sigma_{\k,2m-1}(n)n^{m-\frac{1}{2}} \Omega_{\mathbb{K}}^\alpha(n,2m-1)-(-\beta^2)^{m}\sum_{n=1}^{\infty}\sigma_{\k,2m-1}(n)n^{m-\frac{1}{2}} \Omega_{\mathbb{K}}^\beta(n,1-2m)\nonumber\\
			&= \frac{H 2^{d-1}}{D_\mathbb{K}^{3/2-2m}}\zeta_{\mathbb{K}}(1-2m)\left\{  \left(\frac{\beta}{(2\pi)^d}\right)^{4m-1}  \, \frac{\pi^{d(1-2m)}}{D_\mathbb{K}^{-2m}} \, \big((4m-2)!\big)^d \, (-1)^{r_2} \zeta_\mathbb{K}(2m) \zeta_\mathbb{K}(4m-1)\right.\nonumber\\
			&\hspace{4cm}\left.	-\alpha\,2^{d(1-2m)}  \big((2m-2)!\big)^d \, (-1)^{r_2(1-m)} \,\zeta_\mathbb{K}(0) \zeta_\mathbb{K}(2m-1)\right\},
		\end{align*}
		Moreover, for any number field $\mathbb{K}$ that is not totally real, we obtain the following result:
		\begin{align*} 
			\alpha^{2m}&\sum_{n=1}^{\infty}\sigma_{\k,2m-1}(n)n^{m-\frac{1}{2}} \Omega_{\mathbb{K}}^\alpha(n,2m-1)=(-\beta^2)^{m}\sum_{n=1}^{\infty}\sigma_{\k,2m-1}(n)n^{m-\frac{1}{2}} \Omega_{\mathbb{K}}^\beta(n,1-2m).
		\end{align*}
	\end{theorem}

	\begin{theorem}\label{z3 thm}
		Let $\k$ be an arbitrary number field  with $\alpha, \beta > 0$ satisfy $\alpha \beta = \pi^{2d}$. Then, for any $m \in \mathbb{Z}/\{0\}$,
		\begin{align}\label{z3 eqn}
			&(\alpha^2)^{-m}\left\{\sum_{n=1}^{\infty}\frac{\sigma_{\k,-2m}(n) \Omega_{\mathbb{K}}^\alpha(n,2m)}{n^{m+1}}\right\} -(-\beta^2)^{-m}\left\{\sum_{n=1}^{\infty}\frac{\sigma_{\k,-2m}(n) \Omega_{\mathbb{K}}^\beta(n,-2m)}{n^{m+1}}\right\}\nonumber\\
			&=\frac{H}{2\pi^{2dm}}\log\left(\frac{\alpha}{\beta}\right)\zeta_\mathbb{K}^{2}(2m+1)+\frac{(-1)^{m+1}\pi^{2dm}H}{2}(\alpha^{-4m}-\beta^{-4m})\zeta_\mathbb{K}(2m+1)\zeta_\mathbb{K}(4m+1)\zeta_\mathbb{K}(1-2m)\nonumber \\
			&\hspace{3cm}+\begin{cases}
				\pi^{-2md-1}\zeta_{\mathbb{K}}(0)\zeta_{\mathbb{K}}(2)\zeta_{\mathbb{K}}(2m)\zeta_{\mathbb{K}}(2m+2)
				\left(   \frac{\alpha}{\beta}-\frac{\beta}{\alpha} \right), & \text{if } m > 0, \\
				0, & \text{if } m \le -1.
			\end{cases}
		\end{align}
		
	\end{theorem}
 
	\begin{theorem}\label{z4 thm }
		For a general number field $\k$ with $\alpha\beta=\pi^2$, we get
		\begin{align*} 
			\alpha^{2}&\sum_{n=1}^{\infty}\sigma_{\k,1}(n)\sqrt{n}\,\Omega_\mathbb{K}^{\alpha}(n,-1)
			+\beta^{2}\sum_{n=1}^{\infty}\sigma_{\k,1}(n)\sqrt{n}\,\Omega_\mathbb{K}^{\beta}(n,1)\nonumber\\
			&=  -\frac{H}{2}\zeta_{\mathbb{K}}(-1)\left(\alpha\pi^d\zeta_{\mathbb{K}}^2(0) +\frac{2\alpha^3}{\pi^{d+1}}  \zeta_{\mathbb{K}}(2)\zeta_{\mathbb{K}}'(-2)
			\right)+H\beta\pi^{d-1}\zeta_{\mathbb{K}}^2(0)\left( \ln\left(\frac{\alpha}{\beta}\right)  \zeta_{\mathbb{K}}(-1)-\zeta_{\mathbb{K}}'(-1)\right)\nonumber\\
			&\hspace{6cm}-\beta\pi^{d-1}\gamma_0(\mathbb{K})\zeta_{\mathbb{K}}^2(0)\zeta_{\mathbb{K}}(-1).
		\end{align*}
		The following results are obtained by considering two distinct 
		cases for the number field $\mathbb{K}$:
		\begin{enumerate}
			\item If $\mathbb{K}$ is not totally real, we have
			\begin{align*}
				\alpha^{2}\sum_{n=1}^{\infty}\sigma_{\k,1}(n)\sqrt{n}\,\Omega_\mathbb{K}^{\alpha}(n,-1)
				+\beta^{2}\sum_{n=1}^{\infty}\sigma_{\k,1}(n)\sqrt{n}\,\Omega_\mathbb{K}^{\beta}(n,1)=  -H\beta\pi^{d-1}\zeta_{\mathbb{K}}^2(0)\zeta_{\mathbb{K}}'(-1).
			\end{align*}
			
			\item If $\mathbb{K}$ is neither totally real nor imaginary 
			quadratic, we obtain
			\begin{align*} 
				\alpha^{2}&\sum_{n=1}^{\infty}\sigma_{\k,1}(n)\sqrt{n}\,\Omega_\mathbb{K}^{\alpha}(n,-1)
				+\beta^{2}\sum_{n=1}^{\infty}\sigma_{\k,1}(n)\sqrt{n}\,\Omega_\mathbb{K}^{\beta}(n,1)=0.
			\end{align*}
			
		\end{enumerate}
		
	\end{theorem}

	\section{Preliminaries}
	We  recall  a few special functions and identities that will be used
	throughout the paper. In particular, Meijer $G$-function, which naturally arises in the representation of several special functions needed in our analysis. For $z\neq 0$, it is defined by the Mellin--Barnes integral \cite{erd}
	\begin{equation}
		G_{p,q}^{m,n}\left(
		\begin{matrix}
			a_1,\ldots,a_p\\
			b_1,\ldots,b_q
		\end{matrix}
		\,\middle|\, z
		\right)
		=
		\frac{1}{2\pi i}
		\displaystyle
		\int_{(C)}
		\frac{
			\displaystyle
			\prod_{j=1}^{m}\Gamma(b_j-s)
			\prod_{j=1}^{n}\Gamma(1-a_j+s)
		}{
			\displaystyle
			\prod_{j=m+1}^{q}\Gamma(1-b_j+s)
			\prod_{j=n+1}^{p}\Gamma(a_j-s)
		}
		z^s\,ds,
		\label{meijerG}
	\end{equation}
	where throughout the paper, $\int_{(c)}$ denote the line integral $\int_{c-i\infty}^{c+i\infty}$.  In addition we assume  $0\leq m\leq q$, $0\leq n\leq p$, and the contour $(C)$ is chosen so
	that the poles of the gamma factors in the numerator are appropriately
	separated. More precisely, the poles of
	$\Gamma(b_j-s)$, $1\leq j\leq m$, lie on one side of the contour, while
	those of $\Gamma(1-a_j+s)$, $1\leq j\leq n$, lie on the other side.
	Writing
	\begin{equation*}
		\delta=m+n-\frac{p+q}{2},
	\end{equation*}
	the integral converges for $|\arg z|<\delta\pi$, together with the usual
	additional condition on the boundary of the sector. This function
	contains, as special cases, a wide variety of classical functions.
	
	We recall the following two standard identities for the gamma function. The duplication formula \cite[p.~26, Equation(3.4)]{temme} is
	\begin{equation}
		\Gamma(s)\Gamma\left(s+\frac12\right)
		=
		\frac{\sqrt{\pi}}{2^{\,2s-1}}\Gamma(2s),
		\label{duplication}
	\end{equation}
	while the reflection formula \cite[p.~26, Equation(3.5)]{temme} takes the form
	\begin{equation}
		\Gamma(s)\Gamma(1-s)
		=
		\frac{\pi}{\sin(\pi s)}.
		\label{gamma-reflection}
	\end{equation}
	For $\Re(s)>1\pm z/2$, we have 
	\begin{align}\label{ded prod}
		\sum_{n=1}^{\infty}\sigma_{\k,-z}(n) n^{-s} = \zeta_\k(s)\zeta_\k(s+z),
	\end{align}

	Let $\k$ be any number field and for any $\varepsilon>0$, we have \cite[p.~7, Lemma 2.1]{bgk}
	\begin{align}\label{ded bound}
		\zeta_\k(\sigma+it) \ll
		\begin{cases}
			|t|^{\frac{d}{2}-d\sigma+\varepsilon}
			D_\k^{\frac{1}{2}-\sigma+\varepsilon},
			& \text{if } \sigma \leq 0, \\[6pt]
			|t|^{\frac{d(1-\sigma)}{2}+\varepsilon}
			D_\k^{\frac{1-\sigma}{2}+\varepsilon},
			& \text{if } 0 \leq \sigma \leq 1, \\[6pt]
			|t|^{\varepsilon}D_\k^{\varepsilon},
			& \text{if } \sigma \geq 1.
		\end{cases}
	\end{align}
	The Laurent series expansion of $\zeta_\k(s)$ around $s = 1$ is given by \cite{Hashimoto2004}
	\begin{equation}\label{dedekind_laurent}
		\zeta_\k(s) = \frac{H}{s - 1} + \sum_{n=0}^{\infty} \frac{(-1)^n}{n!} \gamma_n(\k) (s - 1)^n,
	\end{equation}
	where the generalized Stieltjes constants $\gamma_k(\k)$ ($k \ge 0$) are defined by
	$$\gamma_k(\k) = \lim_{N \to \infty}
	\left(
	\sum_{n \leq N} \frac{V_\k(n)(\log n)^k}{n}
	-
	H\frac{(\log N)^{k+1}}{k+1}
	\right)$$
	From the functional equation of $\zeta_\k(s)$ in \eqref{dedakind functional}, it is easy to see the order of the zeros at the non-positive integers as 
	\begin{align}\label{ded zero}
		\operatorname{ord}_{s=-m}\zeta_{\mathbb{K}}(s)
		=
		\begin{cases}
			r_1+r_2-1, & \text{if } m=0 \quad (s=0),\\[4pt]
			r_2, & \text{if } m\geq 1 \text{ is odd}
			\quad (s=-1,-3,-5,\ldots),\\[4pt]
			r_1+r_2, & \text{if } m\geq 2 \text{ is even}
			\quad (s=-2,-4,-6,\ldots).
		\end{cases}
	\end{align}
	
	We would also be using the following  Stirling's formulas of $\Gamma(\sigma+it)$ in a vertical strip $a\leq\sigma\leq b$ \cite[p.~224]{copson}
	\begin{align}\label{stirling}
		|\Gamma(s)|=\sqrt{2\pi}|t|^{\frac{1}{2}-\sigma}e^{-\frac{1}{2}\pi |t|}\left(1+\mathcal{O}\left(\frac{1}{|t|}\right)\right),
	\end{align}          
	as $|T| \to \infty$, and  \cite[p.~140, Formula 5.11.3]{nist}
	\begin{align}\label{striling2}
		\Gamma(z)\sim e^{-z}z^z\left(\frac{2\pi}{z}\right)^{1/2}, \quad z\to\infty\ \mathrm{in}\ |\arg (z)|<\pi.
	\end{align}
	These identities, together with the Meijer $G$-functions, will be used in the derivation of the results presented in the subsequent sections.

	\section{Proofs}
	In this section, we present the proofs of the stated results and derive some additional corollaries from Theorem \ref{main theorem K z}. To this end, we begin with the following lemma.
	\begin{lemma}\label{omega int}
		For $c=\Re(s)>1\pm\Re\left(\frac{z}{2}\right)$ and arbitrary number field $\k $ 
		\begin{align}
			&\Omega_{\mathbb{K}}^\rho(x,z)=\frac{1}{2\pi i}\int_{(c)}\frac{\zeta_{\mathbb{K}}\left(1-s-\frac{z}{2}\right)\zeta_{\mathbb{K}}\left(1-s+\frac{z}{2}\right)}
			{2\cos \frac{\pi}{2}\left(s+\frac{z}{2}\right)}\left(x\frac{\rho^2}{\pi^{2d}}\right)^{-s}\,ds.
		\end{align}
	\end{lemma}
	\begin{proof}
		From the definition \eqref{omega_k square} and \eqref{meijerG}, we have
		\begin{align}
			\Omega_{\mathbb{K}}^\rho(x,z)=&\frac{\pi^{d-1}}{D_\mathbb{K}}\sum_{j=1}^{\infty}\frac{\sigma_{\k,-z}(j)}{j^{-\frac{z}{2}}}\frac{1}{2\pi i}\int_{(L)}\frac{\Gamma\left(\frac{z}{4}-s\right)^{r_1+r_2}\Gamma\left(\frac{z}{4}-s+\frac{1}{2}\right)^{r_2+1}}
			{\Gamma\left(s-\frac{z}{4}+\frac{1}{2}\right)^{r_2+r_1-1}\Gamma\left(s-\frac{z}{4}+1\right)^{r_2}}\nonumber\\
			&\hspace{4.5cm}\times  \frac{ \Gamma\left(-\frac{z}{4}-s\right)^{r_1+r_2}\Gamma\left(-\frac{z}{4}-s+\frac{1}{2}\right)^{r_2}}
			{\Gamma\left(s+\frac{z}{4}+\frac{1}{2}\right)^{r_1+r_2}\Gamma\left(s+\frac{z}{4}+1\right)^{r_2}}
			\left(\frac{x^2\rho^4j^2}{D_\mathbb{K}^4}
			\right)^{s}\,ds,\label{Om1}
		\end{align}	
		where $L=\Re(s)<-\frac{1}{2}\pm\Re\left(\frac{z}{2}\right)$. Now taking $s\to-s/2$, and by using the reflection formula \eqref{gamma-reflection}  and duplication formula  \eqref{duplication} in \eqref{Om1}, we get  
		\begin{align}
			\Omega_{\mathbb{K}}^\rho(x,z)	&=A\sum_{j=1}^{\infty}\frac{\sigma_{\k,-z}(j)}{j^{-\frac{z}{2}}}
			\frac{1}{2\pi i}\int_{(c)}\frac{\left(\Gamma\left(s+\frac{z}{2}\right)\Gamma\left(s-\frac{z}{2}\right)\right)^{r_1+r_2}}
			{\left(\Gamma\left(1-s-\frac{z}{2}\right)\Gamma\left(1-s+\frac{z}{2}\right)\right)^{r_2} }\frac{\cos\frac{\pi}{2}\left(s+\frac{z}{2}\right)^{r_1-1}}{\cos\frac{\pi}{2}\left(s-\frac{z}{2}\right)^{r_1}}
			\left(\frac{x\rho^2j4^d}{D_\mathbb{K}^2}
			\right)^{-s}\,ds,\label{om4}
		\end{align}
		where $A =D_\mathbb{K}^{-1}2^{2r_1+2r_2-1}\pi^{2r_2} $ and  $c=\Re(s)>1\pm\Re\left(\frac{z}{2}\right)$. Note that by using \eqref{ded prod} in \eqref{om4} yields
		
		\begin{align}
			\Omega_{\mathbb{K}}^\rho(x,z)	&=\frac{A}{2\pi i}\int_{(c)}\frac{\left(\Gamma\left(s+\frac{z}{2}\right)\Gamma\left(s-\frac{z}{2}\right)\right)^{r_1+r_2}\cos\frac{\pi}{2}\left(s+\frac{z}{2}\right)^{r_1-1}}
			{\left(\Gamma\left(1-s-\frac{z}{2}\right)\Gamma\left(1-s+\frac{z}{2}\right)\right)^{r_2}\cos\frac{\pi}{2}\left(s-\frac{z}{2}\right)^{r_1} }\nonumber\\
			&\hspace{4cm}\times \zeta_{\mathbb{K}}\left(s+\frac{z}{2}\right)\zeta_{\mathbb{K}}\left(s-\frac{z}{2}\right)
			\left(\frac{x\rho^24^d}{D_\mathbb{K}^2}
			\right)^{-s}\,ds.\label{Om3}
		\end{align}
		Upon rearranging the functional equation \eqref{dedakind functional} of the Dedekind zeta function, we obtain 
		\begin{align}\label{ded function2}
			\zeta_{\mathbb{K}}(1-s)=D_{\mathbb{K}}^{s-\frac{1}{2}}2^{d(1-s)-r_2}\pi^{d(1-s)-r_1-r_2}\frac{\Gamma(  s)^{r_1 + r_2}}{\Gamma(1-s)^{r_2}} 
			\cos\left(\frac{\pi s}{2}\right)^{r_1} 
			\zeta_{\mathbb{K}}( s).
		\end{align}
		Using the \eqref{ded function2} in \eqref{Om3}, we deduce the required result.
	\end{proof}
	
	A generalization of $\Omega_\pi(x)$ in terms of $z$ was obtained by Dixit and Gupta \cite{dixitgupta2} as stated in  \eqref{omega z}. However, their result was not presented in the form of Koshliakov's result \eqref{Omega2}. In the following proposition, we establish another  generalization in   $z$ and  for arbitrary number field $\k$,  $\Omega_{\mathbb{K}}^\rho(x,z)$, extending Result \eqref{Omega2} in the spirit of Koshliakov.

	\begin{proposition}\label{1p11}
		Let $x > 0$, $\rho \neq 0$, and $z \in \mathbb{C}$ with $\operatorname{Re}(z) > -1$ and $z \neq 0, 1$. Then for any number filed $\k$, we get
		\begin{align}\label{omega xx}
			\Omega_\k^\rho(x, z) &=- \frac{\zeta_{\mathbb{K}}(0)\zeta_\k(z)}{\pi} \left(\frac{\rho^2}{\pi^{2d}}x\right)^{\frac{z}{2} - 1} - \frac{H\zeta_\k(1 - z)}{2\cos\left(\frac{\pi z}{2}\right)} \left(\frac{\rho^2}{\pi^{2d}}x\right)^{-\frac{z}{2}} - \frac{H\zeta_\k(1 + z)}{2} \left(\frac{\rho^2}{\pi^{2d}}x\right)^{\frac{z}{2}} \nonumber\\
			&\quad\hspace{2cm} + \frac{1}{\pi}\left(\frac{\rho^2}{\pi^{2d}}x\right)^{1 + \frac{z}{2}} \sum_{j=1}^{\infty} \frac{\sigma_{\k,-z}(j)}{\left(\frac{\rho^2}{\pi^{2d}}x\right)^2 + j^2},
		\end{align}
		where the removable singularities at odd integers $z\geq 3$ are understood in the limiting sense.
	\end{proposition}
	
	\begin{proof}[\textbf{Proposition \textup{\ref{1p11}}}][]
		From \eqref{omega int}, we see that $	\Omega_\k^\rho(x, z)$ is 	defined for $c=\Re(s)>1\pm\Re\left(\frac{z}{2}\right)$
		\begin{align}
			&\Omega_{\mathbb{K}}^\rho(x,z)=\frac{1}{2\pi i}\int_{(c)}\frac{\zeta_{\mathbb{K}}\left(1-s-\frac{z}{2}\right)\zeta_{\mathbb{K}}\left(1-s+\frac{z}{2}\right)}
			{2\cos \frac{\pi}{2}\left(s+\frac{z}{2}\right)}\left(x\frac{\rho^2}{\pi^{2d}}\right)^{-s}\,ds.\nonumber
		\end{align}
		 
		Next we shift the line of integration to the left from $\operatorname{Re}(s) = c$ to $\operatorname{Re}(s) = c'$, where
		\begin{equation*}
			-1 - \bigg|\operatorname{Re}\left(\frac{z}{2}\right) \bigg|< c' < -\left|\operatorname{Re}\left(\frac{z}{2}\right)\right|.
		\end{equation*}
		To that end, consider the contour formed by the lines $[c-iT,c+iT], \  [c+iT,-c'-iT], \ 
		[-c'+iT,c_1-iT], \  \text{and} \ 
		[-c'-iT,c-iT]$.  From \eqref{ded bound}, $|\zeta_\k(1 - s \pm \frac{z}{2})|$ grows at most polynomially in $|\operatorname{Im}(s)|$ for any vertical strip, whereas $\left|\cos\left(\frac{\pi}{2}\left(s + \frac{z}{2}\right)\right)\right|$ has exponential growth as $|\operatorname{Im}(s)| \to \infty$. Hence, the integrals along the horizontal segments vanish in the limit $|\operatorname{Im}(s)| \to \infty$. The integrand   has   three distinct simple poles inside the contour at $s = 1 - \frac{z}{2}$, $s = \frac{z}{2}$, and $s = -\frac{z}{2}$. Let $\operatorname{R}_{a}$ denotes the residue of the integrand at the point $s=a$. By Cauchy's residue theorem
		\begin{equation} 
			\Omega_\k^\rho(x, z) = \operatorname{R}_{ 1 - \frac{z}{2}} + \operatorname{R}_{ \frac{z}{2}}   + \operatorname{R}_{ -\frac{z}{2}} + \frac{1}{2\pi i} \int_{(c')} \frac{\zeta_{\mathbb{K}}\left(1-s-\frac{z}{2}\right)\zeta_{\mathbb{K}}\left(1-s+\frac{z}{2}\right)}
			{2\cos \frac{\pi}{2}\left(s+\frac{z}{2}\right)}\left(x\frac{\rho^2}{\pi^{2d}}\right)^{-s}\,ds.\nonumber
		\end{equation}
		The respective residues is given by
		\begin{align*}
			\operatorname{R}_{1 - \frac{z}{2}} &= \frac{\zeta_\k(z)\zeta_\k(0)}{-\pi} \left(\frac{x\rho^2}{\pi^{2d}}\right)^{\frac{z}{2} - 1},\ 
			\operatorname{R}_{ \frac{z}{2}} = -\frac{H\zeta_\k(1 - z)}{2\cos\left(\frac{\pi z}{2}\right)}\left(\frac{x\rho^2}{\pi^{2d}}\right)^{-\frac{z}{2}},\
			\operatorname{R}_{ -\frac{z}{2}}  = -H\frac{\zeta_\k(1 + z)}{2}   \left(\frac{x\rho^2}{\pi^{2d}}\right)^{\frac{z}{2}}.
		\end{align*}
		Therefore, we have 
		\begin{align}\label{z111}
			\Omega_\k^\rho(x, z) =  -\frac{\zeta_\k(z)\zeta_\k(0)}{\pi}& \left(x\frac{\rho^2}{\pi^{2d}}\right)^{\frac{z}{2} - 1}-\frac{H\zeta_\k(1 - z)}{2\cos\left(\frac{\pi z}{2}\right)}\left(x\frac{\rho^2}{\pi^{2d}}\right)^{-\frac{z}{2}} -H\frac{\zeta_\k(1 + z)}{2}   \left(x\frac{\rho^2}{\pi^{2d}}\right)^{\frac{z}{2}}\nonumber\\
			&  + \frac{1}{2\pi i} \int_{(c')}\frac{\zeta_{\mathbb{K}}\left(1-s-\frac{z}{2}\right)\zeta_{\mathbb{K}}\left(1-s+\frac{z}{2}\right)}
			{2\cos \frac{\pi}{2}\left(s+\frac{z}{2}\right)}\left(x\frac{\rho^2}{\pi^{2d}}\right)^{-s}\,ds.
		\end{align}
		Observe that the boundary condition over the line integral,  $\operatorname{Re}(s) = c' < -\left|\operatorname{Re}\left(\frac{z}{2}\right)\right|$, can be rewritten as $\operatorname{Re}\left(1 - s \pm \frac{z}{2}\right) > 1$. By invoking \eqref{ded prod}, we get
		\begin{align*}
			\frac{1}{2\pi i} \int_{(c')}& \frac{\zeta_{\mathbb{K}}\left(1-s-\frac{z}{2}\right)\zeta_{\mathbb{K}}\left(1-s+\frac{z}{2}\right)}
			{2\cos \frac{\pi}{2}\left(s+\frac{z}{2}\right)}\left(x\frac{\rho^2}{\pi^{2d}}\right)^{-s}\,ds \\
			& = \sum_{j=1}^{\infty} \sigma_{\k,z}(j) j^{-1 - \frac{z}{2}} \cdot \frac{1}{2\pi i} \int_{(c')} \frac{\left(\frac{x\rho^2}{j\pi^{2d}}\right)^{-s}}{2\cos\left(\frac{\pi}{2}\left(s + \frac{z}{2}\right)\right)} \, ds.
		\end{align*}
		Applying the change of variable $w = s + \frac{z}{2}$, we have
		\begin{align*}
			\frac{1}{2\pi i} \int_{(c')}& \frac{\zeta_{\mathbb{K}}\left(1-s-\frac{z}{2}\right)\zeta_{\mathbb{K}}\left(1-s+\frac{z}{2}\right)}
			{2\cos \frac{\pi}{2}\left(s+\frac{z}{2}\right)}\left(x\frac{\rho^2}{\pi^{2d}}\right)^{-s}\,ds   \nonumber\\
			&= \left(x\frac{\rho^2}{\pi^{2d}}\right)^{\frac{z}{2}} \sum_{j=1}^{\infty} \sigma_{\k,z}(j) j^{-1 - z} \cdot \frac{1}{2\pi i} \int_{(c'')} \frac{\left(\frac{x\rho^2}{j\pi^{2d}}\right)^{-w}}{2\cos\left(\frac{\pi w}{2}\right)} \, dw.
		\end{align*}
		Note that $c''=c'+\operatorname{Re}\left(\frac{z}{2}\right)$ satisfies $-1<c''<\operatorname{Re}(z)$ when $\operatorname{Re}(z)\geq 0$, and $-1+\operatorname{Re}(z)<c''<0$ when $\operatorname{Re}(z)<0$. So for $0 \le \Re(z) \le 1$, it satisfies $-1<c''<1$.  Now we use  the standard Mellin inversion formula $\frac{1}{2\pi i} \int_{(c'')} \frac{Y^{-w}}{2\cos(\pi w / 2)} \, dw = \frac{1}{\pi}\frac{Y}{Y^2 + 1}$ for $-1 < c'' < 1$  from \cite[p.~182 Equation (4.2)]{IMT}, together with $j^{-z}\sigma_{\k,z}(j) = \sigma_{\k,-z}(j)$, yields
		\begin{equation*}
			\frac{1}{2\pi i} \int_{(c')} \frac{\zeta_{\mathbb{K}}\left(1-s-\frac{z}{2}\right)\zeta_{\mathbb{K}}\left(1-s+\frac{z}{2}\right)}
			{2\cos \frac{\pi}{2}\left(s+\frac{z}{2}\right)}\left(x\frac{\rho^2}{\pi^{2d}}\right)^{-s}\,ds    = \frac{\left(x\frac{\rho^2}{\pi^{2d}}\right)^{1 + \frac{z}{2}}}{\pi} \sum_{j=1}^{\infty} \frac{\sigma_{\k,-z}(j)}{\left(x\frac{\rho^2}{\pi^{2d}}\right)^2 + j^2}.
		\end{equation*}
		Substituting this in \eqref{z111}, we prove the result for $0\leq\Re(z)\leq1$. To establish the result for a wider range of $z$, we first examine the absolute convergence of the infinite series on the right-hand side. Let  $\delta= \operatorname{Re}(z)$ and for every integer $j \ge 1$,
		$\left(x\frac{\rho^2}{\pi^{2d}}\right)^2 + j^2 > j^2$ with the identity \eqref{ded prod}, it follows that
		\begin{equation*}
			\bigg|	\sum_{j=1}^{\infty} \frac{|\sigma_{\k,-z}(j)|}{\left(x\frac{\rho^2}{\pi^{2d}}\right)^2  + j^2}\bigg| < \sum_{j=1}^{\infty} \frac{\sigma_{\k,-\delta}(j)}{j^2}= \zeta_\k(2)\zeta_\k(2 + \delta).
		\end{equation*}
		where $s=2> \max(1, 1 - \delta)$ reduces to $\delta > -1$. Thus result follows for $\Re(z)>-1$.
	\end{proof}
	 
	\begin{remark}
		Setting $\rho = \pi^d$  and taking the limit $z \to 0$ in Proposition \ref{1p11} recovers  another   series representation of $\Omega^{\pi^d}_\k(x)$.  By using the Laurent expansions of  $\zeta_\k(1 \pm z)$ and Taylor series expansions of $x^{\pm\frac{z}{2}}$ and $\sec\left(\frac{\pi z}{2}\right) $  for $z\to 0$, we have
		\begin{align*}
			\lim_{z\to 0}	&\left(	-\frac{H\zeta_\k(1 - z)}{2\cos\left(\frac{\pi z}{2}\right)} x^{-\frac{z}{2}} - \frac{H\zeta_\k(1 + z)}{2} x^{\frac{z}{2}}\right) \\
			&=\lim_{z\to 0} \left(H\left(\frac{H}{2z} - \frac{H}{4}\log x - \frac{\gamma_0(\k)}{2}\right) +H \left(-\frac{H}{2z} - \frac{H}{4}\log x - \frac{\gamma_0(\k)}{2}\right) + O(z)\right) \\
			&= -H\gamma_0(\k) - \frac{H^2}{2}\log x.
		\end{align*}
		Substituting  this  limit in \eqref{omega xx} gives
		\begin{equation}\label{omega kk}
			\lim_{z \to 0}\Omega_\k^{\pi^d}(x,z) = \Omega_\k^{\pi^d}(x) =-H\gamma_0(\k) - \frac{H^2}{2}\log x - \frac{\zeta_{\mathbb{K}}^2(0)}{\pi x} + \frac{x}{\pi}\sum_{j=1}^{\infty} \frac{d_\k(j)}{x^2 + j^2}.
		\end{equation}
		If we take $\k=\mathbb{Q}$ in the above equation and using the fact that $\zeta(0)=-1/2$, gives the representation of $\Omega_\pi(x)$ stated in \eqref{Omega2}.
	\end{remark}
	Next we present another representation of $\zeta_\k(1 + 2m)$ in term of infinite series for  $m\in \mathbb{N}$.	
	\begin{corollary}\label{cc23}
	Let  $\k$  is neither totally real nor imaginary quadratic field, then for $x>0$ and $m\in\mathbb{N}$, we get
\begin{align*} 
 \zeta_\k(1 + 2m)=-\frac{2}{H}\left( x^{-m} \Omega_\k^{\pi^d}(x, 2m)- \frac{x}{\pi} \sum_{j=1}^{\infty} \frac{\sigma_{\k,-2m}(j)}{ x ^2 + j^2}\right).
\end{align*} 
	\end{corollary}
		\begin{proof}[\textbf{Corollary \textup{\ref{cc23}}}][]
	 By substituting $z=2m$, $\rho=\pi^d$ in Proposition \ref{1p11} and by using the fact that  $\k$  is neither totally real nor imaginary quadratic field, we get the required result.
	\end{proof}
	
	\begin{proof}[\textbf{Theorem \textup{\ref{main eqn K z}}}][]

		Our proof of the transformation formula \eqref{main eqn K z} begins with a convergence argument. We first show that the series $$	\sum_{n=1}^{\infty}\frac{\sigma_{\k,-z}(n)n^{\frac{z}{2}} \Omega_{\mathbb{K}}^\alpha(n,z)}{n^{2m+1}}$$ converges absolutely. To do this, we first need to see the convergence of $\Omega_{\mathbb{K}}^\alpha(n,z)$, which is defined  in \eqref{omega_k square}. Note that by  \eqref{om4} for $c=\Re(s)>1\pm\Re\left(\frac{z}{2}\right)$, we have 
		\begin{align}
			\bigg| \Omega_{\mathbb{K}}^\alpha(n,z)\bigg|&<\frac{2^{2(r_1+r_2-1)}\pi^{2r_2-1}}{D_\k}\left(\frac{n\alpha^24^d}{D_\mathbb{K}^2}
			\right)^{-c}\sum_{j=1}^{\infty}\frac{\sigma_{\k,-z}(j)}{j^{c-\frac{z}{2}}}\nonumber\\
			&	\hspace{2cm}\times\int_{-\infty}^{\infty}\bigg|\frac{\left(\Gamma\left(c+it+\frac{z}{2}\right)\Gamma\left(c+it-\frac{z}{2}\right)\right)^{r_1+r_2}}
			{\left(\Gamma\left(1-c-it-\frac{z}{2}\right)\Gamma\left(1-c-it+\frac{z}{2}\right)\right)^{r_2} }\frac{\cos\frac{\pi}{2}\left(c+it+\frac{z}{2}\right)^{r_1-1}}{\cos\frac{\pi}{2}\left(c+it-\frac{z}{2}\right)^{r_1}}\bigg|
			\,dt.\label{ss2}
		\end{align}
		Note that by invoking  the Stirling's formula \eqref{stirling} in \eqref{ss2}, we get 
		\begin{align}
			\bigg| \Omega_{\mathbb{K}}^\alpha(n,z)\bigg|&\ll\frac{2^{2(r_1+r_2-1)}\pi^{2r_2-1}}{D_\k}\left(\frac{n\alpha^24^d}{D_\mathbb{K}^2}
			\right)^{-c}\sum_{j=1}^{\infty}\frac{\sigma_{\k,-z}(j)}{j^{c-\frac{z}{2}}}\int_{-\infty}^{\infty}\vert{}t\vert{}^{(2c-1)(r_1+2r_2)} e^{-\pi\vert{}t\vert{}(r_1 + 1/2)}\,dt\nonumber\\
			&\ll n^{-c}\sum_{j=1}^{\infty}\frac{\sigma_{\k,-z}(j)}{j^{c-z/2}}.
		\end{align}
		The absolute convergence for $c > 1 \pm \text{Re}\left(\frac{z}{2}\right)$ follows immediately from the identity \eqref{ded prod} evaluated at $s = c - \frac{z}{2}$.
		
		We now verify the absolute convergence of the series 
		\eqref{lambert square}. Using the estimate $|\Omega_{\mathbb{K}}^\alpha(n,z)|\ll_zn^{-c}$, 
		we obtain, for any positive integer $m$ and 
		$\operatorname{Re}(s)>1\pm z/2$,
		\begin{align*}
			\bigg|\sum_{n=1}^{\infty}\frac{\sigma_{\k,-z}(n)n^{\frac{z}{2}} \Omega_{\mathbb{K}}^\alpha(n,z)}{n^{2m+1}}\bigg|\ll	\sum_{n=1}^{\infty}\bigg|\frac{\sigma_{\k,-z}(n) }  {n^{2m+1-z/2+c}}\bigg|.
		\end{align*}
		The absolute convergence for $c > 1 \pm \text{Re}\left(\frac{z}{2}\right)$ follows immediately from the identity \eqref{ded prod} evaluated at $s =2m+1 +c - \frac{z}{2}$. For negative values of $m$, it will follow from the similar argument.
		
		We now prove the transformation formula \eqref{main eqn K z} for $\operatorname{Re}(z)\geq 0$ and $m\in\mathbb{N}$. To this end, we make use of Lemma \ref{omega int} and the identity \eqref{ded prod}. Applying these to the series \eqref{lambert square}, we have
		
		\begin{align}\nonumber 
			\sum_{n=1}^{\infty}&\frac{\sigma_{\k,-z}(n)n^{\frac{z}{2}} \Omega_{\mathbb{K}}^\alpha(n,z)}{n^{2m+1}}  =\sum_{n=1}^{\infty}\frac{\sigma_{\k,-z}(n) }{n^{2m+1-\frac{z}{2}}}\frac{1}{2\pi i}\int_{(c)}\frac{\zeta_{\mathbb{K}}\left(1-s-\frac{z}{2}\right)\zeta_{\mathbb{K}}\left(1-s+\frac{z}{2}\right)}
			{2\cos \frac{\pi}{2}\left(s+\frac{z}{2}\right)}\left(x\frac{\rho^2}{\pi^{2d}}\right)^{-s}\,ds.\nonumber
		\end{align}
		where $\Re(s)=c>1+\Re\left(\frac{z}{2}\right)$. Since the series is absolutely convergent, we interchange the order of summation and integration to obtain
		 
		\begin{align}
			\sum_{n=1}^{\infty}&\frac{\sigma_{\k,-z}(n)n^{\frac{z}{2}} \Omega_\mathbb{K}^\alpha(n,z)}{n^{2m+1}}=\frac{1}{2\pi i}\int_{(c)}\frac{G_\mathbb{K}(m,s,z)}{2\cos\frac{\pi}{2}\left(s+\frac{z}{2}\right)}\left(\frac{\alpha^2}{\pi^{2d}}\right)^{-s}\,ds,\label{pp0} 
		\end{align}
		where $G_\mathbb{K}(s,m,z)=\zeta_{\mathbb{K}}\left(2m+1+s-\frac{z}{2}\right)\zeta_{\mathbb{K}}\left(2m+1+s+\frac{z}{2}\right)\zeta_{\mathbb{K}}\left(1-s-\frac{z}{2}\right)\zeta_{\mathbb{K}}\left(1-s+\frac{z}{2}\right).
		$
		
		We take a rectangular contour $C$ whose vertices are $c-iT$, $c+iT$, $-\lambda+iT$, and $-\lambda-iT$, traversed along the corresponding line segments. Here, we take
		$
		c=c'+\operatorname{Re}\left(\frac{z}{2}\right) (1<c'<3),
		$
		and
		$
		\lambda=2m+\operatorname{Re}\left(\frac{z}{2}\right)+c',
		$
		so that
		$
		-2m-3-\operatorname{Re}\left(\frac{z}{2}\right)
		<-\lambda<
		-2m-1-\operatorname{Re}\left(\frac{z}{2}\right).
		$
		Note that the integrand has the only simple poles inside the contour at $-2m\pm\frac{z}{2},\ \pm\frac{z}{2}$ and $s=-2j+1-\frac{z}{2}$ for $0\leq j\leq m+1$ due to Dedekind zeta functions and $
		\cos\left(\frac{\pi}{2}\left(s+\frac{z}{2}\right)\right)
		$ respectively. Therefore, by the Cauchy residue theorem, we have 
		\begin{align}
			\frac{1}{2\pi i}&\left[ \int_{c-iT}^{c+iT} + \int_{c+iT}^{-\lambda+iT} +\int_{-\lambda+iT}^{-\lambda-iT} +\int_{-\lambda-iT}^{c-iT}  \right]  \frac{G_\mathbb{K}(m,s,z)}{2\cos\frac{\pi}{2}\left(s+\frac{z}{2}\right)}\left(\frac{\alpha^2}{\pi^{2d}}\right)^{-s}\,ds \nonumber \\
			&\qquad =R_{z/2} + R_{-z/2} + R_{-2m-\frac{z}{2}}+R_{-2m+\frac{z}{2}}\sum_{k=0}^{m+1}  R_{1 - 2k - z/2},\label{pp1} 
		\end{align}
		here, $R_b$ denotes the residue of the integrand at the point $s=b$. The residue at these poles are given by
		\begin{align}
			R_{-2m+z/2} &= \frac{H}{2}(-1)^m \left(\frac{\alpha^2}{\pi^{2d}}\right)^{2m-\frac{z}{2}} \sec\left( \frac{\pi z}{2} \right)
			\zeta_{\mathbb{K}}(1 + 2m) \zeta_{\mathbb{K}}(1 + z) \zeta_{\mathbb{K}}(2m+1 - z), \nonumber \\
			R_{-2m-z/2} &= \frac{H}{2}(-1)^m\left(\frac{\alpha^2}{\pi^{2d}}\right)^{2m+\frac{z}{2}}\zeta_{\mathbb{K}}(1 + 2m) \zeta_{\mathbb{K}}(1 - z) \zeta_{\mathbb{K}}(2m+1 + z), \nonumber \\
			R_{z/2} &= -\frac{H}{2}\left(\frac{\alpha^2}{\pi^{2d}}\right)^{-\frac{z}{2}}\sec\left( \frac{\pi z}{2} \right)\zeta_{\mathbb{K}}(1+2m)\zeta_{\mathbb{K}}(1-z)\zeta_{\mathbb{K}}(1+2m+z),
			\nonumber \\
			R_{-z/2} &= -\frac{H}{2}\left(\frac{\alpha^2}{\pi^{2d}}\right)^{\frac{z}{2}}\zeta_{\mathbb{K}}(1+2m)\zeta_{\mathbb{K}}(1+z)\zeta_{\mathbb{K}}(1+2m-z),
			\nonumber \\
			R_{1 - 2k - z/2} &= (-1)^{k+1}\frac{1}{\pi} \left(\frac{\alpha^2}{\pi^{2d}}\right)^{2k+\frac{z}{2}-1}\zeta_{\mathbb{K}}(2 + 2m - 2k - z)\zeta_{\mathbb{K}}(2m-2k+2)\zeta_{\mathbb{K}}(2k+z)\zeta_{\mathbb{K}}(2k). \nonumber 
		\end{align}
		Note that, by \eqref{ded bound}, the numerator of the integrand,  $|\zeta_\k(1 - s \pm \frac{z}{2})|$ and $\zeta_\k\left(s\pm \frac{z}{2}\right)$, grow at most polynomially in $|\operatorname{Im}(s)|$ within any vertical strip. Whereas by the reflection formula \eqref{gamma-reflection} and Stirling formula \eqref{stirling},  $\frac{1}{\left|\cos\left(\frac{\pi}{2}\left(s + \frac{z}{2}\right)\right)\right| } $ decays exponentially as $|\operatorname{Im}(s)| \to \infty$. Hence, the integrals along the horizontal  integrals in \eqref{pp1}  vanish in the limit.

		Therefore, from the equations \eqref{pp0} and \eqref{pp1}, we get 
		\begin{align}
			\label{k1}
			\sum_{n=1}^{\infty}\frac{\sigma_{\k,-z}(n)n^{\frac{z}{2}} \Omega_\mathbb{K}^\alpha(n,z)}{n^{2m+1}}
			= &\frac{1}{2\pi i} \int_{(-\lambda)} \frac{G_\mathbb{K}(m,s,z)}{2\cos\frac{\pi}{2}\left(s+\frac{z}{2}\right)}\left(\frac{\alpha^2}{\pi^{2d}}\right)^{-s}\,ds\nonumber \\
			&+ R_{z/2} + R_{-z/2} +R_{-2m-\frac{z}{2}}+R_{-2m+\frac{z}{2}} \sum_{k=0}^{m+1} R_{1-2k - z/2}.
		\end{align}
		
		We now evaluate the integral in  the right \eqref{k1} via change of variables $s = -s - 2m$.
		Using the symmetry $G_\mathbb{K}(-2m - s,m, z) = G_\mathbb{K}(s,m, z)=G_\mathbb{K}(s,m, -z)$, for $2m+1+\Re(z/2)<\lambda<2m+3+\Re(z/2)$, so $\lambda= 2m+c'+\Re(z/2)$ for $(1<c'<3)$ yields 
		\begin{align}
			\frac{1}{2\pi i} \int_{(-\lambda)}& \frac{G_\mathbb{K}(m,s,z)}{2\cos\frac{\pi}{2}\left(s+\frac{z}{2}\right)}\left(\frac{\alpha^2}{\pi^{2d}}\right)^{-s}\,ds \nonumber \\
			&= (-1)^m \left(\frac{\alpha^2}{\pi^{2d}}\right)^{2m}\frac{1}{2\pi i}\int_{(c'+\Re(z/2))} \frac{G_\mathbb{K}(m,s,-z)}{2\cos\frac{\pi}{2}\left(s-\frac{z}{2}\right)}\left(\frac{\alpha^2}{\pi^{2d}}\right)^{s}\,ds\nonumber \\
			&= (-1)^m \left(\frac{\alpha^2}{\pi^{2d}}\right)^{2m}\frac{1}{2\pi i}\int_{(c'+\Re(z/2))} \frac{G_\mathbb{K}(m,s,-z)}{2\cos\frac{\pi}{2}\left(s-\frac{z}{2}\right)}\left(\frac{\left(\frac{\pi^{4d}}{\alpha^2}\right)}{\pi^{2d}}\right)^{-s}\,ds\nonumber\\
			&= (-1)^m\left(\frac{\alpha^2}{\pi^{2d}}\right)^{2m}\sum_{n=1}^{\infty}\frac{\sigma_{(\k,z)}(n)n^{-\frac{z}{2}} \Omega_\mathbb{K}^\frac{\pi^{2d}}{\alpha}(n,-z)}{n^{2m+1}}. \label{pp2}
		\end{align}
		Taking $\alpha\beta=\pi^2$, and combining \eqref{k1} with \eqref{pp2}, we obtain
		\begin{align}
			\sum_{n=1}^{\infty}&\frac{\sigma_{\k,-z}(n)n^{\frac{z}{2}} \Omega_{\mathbb{K}}^\alpha(n,z)}{n^{2m+1}}-\left(R_{\frac{z}{2}}+R_{-\frac{z}{2}}\right)\nonumber\\
			&= (-1)^m \left(\frac{\alpha^2}{\pi^{2d}}\right)^{2m}\sum_{n=1}^{\infty}\frac{\sigma_{\k,z}(n)n^{-\frac{z}{2}} \Omega_\mathbb{K}^\beta(n,-z)}{n^{2m+1}}+\left(R_{-2m+\frac{z}{2}}+R_{-2m-\frac{z}{2}}+\sum_{k=0}^{m+1}R_{1-2k-\frac{z}{2}}\right).\nonumber
		\end{align}
		Substituting the respective residue values into the above expression, we get
		\begin{align}
			&\frac{H}{2}\zeta_{\mathbb{K}}(2m+1) \left(   
			\left(\frac{\alpha^2}{\pi^{2d}}\right)^{-z/2}\frac{\zeta_{\mathbb{K}}(1-z)\zeta_{\mathbb{K}}(1+2m+z)}{\cos\frac{\pi z}{2}}+\left(\frac{\alpha^2}{\pi^{2d}}\right)^{z/2}\zeta_{\mathbb{K}}(1+z)\zeta_{\mathbb{K}}(1+2m-z)
			\right)\nonumber\\
			&\hspace{5cm}+\sum_{n=1}^{\infty}\frac{\sigma_{\k,-z}(n)n^{\frac{z}{2}} \Omega_{\mathbb{K}}^\alpha(n,z)}{n^{2m+1}}\nonumber\\
			&= \left(-\frac{\alpha^4}{\pi^{4d}}\right)^{m}\left\{\frac{H\zeta_{\mathbb{K}}(2m+1)}{2} \left(   
			\left(\frac{\alpha^2}{\pi^{2d}}\right)^{-z/2}\frac{\zeta_{\mathbb{K}}(1+z)\zeta_{\mathbb{K}}(1+2m-z)}{\cos\frac{\pi z}{2}}\right.\right.\nonumber\\
			&\left.\left.\hspace{4.8cm}+\left(\frac{\alpha^2}{\pi^{2d}}\right)^{z/2}\zeta_{\mathbb{K}}(1-z)\zeta_{\mathbb{K}}(1+2m+z)
			\right)+\sum_{n=1}^{\infty}\frac{\sigma_{\k,z}(n)n^{-\frac{z}{2}} \Omega_{\mathbb{K}}^\beta(n,-z)}{n^{2m+1}}\right\}\nonumber\\
			&\hspace{2cm}+\frac{1}{\pi}\sum_{k=0}^{m+1}(-1)^{k+1} \left(\frac{\alpha^2}{\pi^{2d}}\right)^{2k+\frac{z}{2}-1}\zeta_{\mathbb{K}}(2 + 2m - 2k - z)\zeta_{\mathbb{K}}(2m-2k+2)\zeta_{\mathbb{K}}(2k+z)\zeta_{\mathbb{K}}(2k)\nonumber.
		\end{align}
		 
		Finally, multiplying by $(\alpha^2)^{-m}$ and using $\alpha\beta=\pi^{2d}$, together with the identity
		$$
		(\alpha^2)^{-m}\left(\frac{\alpha^2}{\pi^{2d}}\right)^{2k+\frac{z}{2}-1}=\pi^{-2md }   \left(\frac{\alpha}{\beta}\right)^{2k - m - 1 + \frac{z}{2}}.
		$$
		we arrive at the required result.
		 	 
	\end{proof}
	 
	\begin{proof}[\textbf{Corollary \textup{\ref{main theorem rational field}}}][]
		First we show that for $\k=\mathbb{Q}$ in  \eqref{omega_k square} gives \eqref{omega}, i.e.
		\begin{align}\label{omega k=q}
			\Omega^\rho_\mathbb{Q}(x,z)=	\Omega_{\rho}(x,z).
		\end{align}
		For the rational number field, $\mathbb{K}=\mathbb{Q}$, the degree $d$ is $1$ with $r_1=1$, $r_2=1$ and $D_\k=1$. The Meijer $G$-function in the \eqref{omega_k square} reduces as
		\begin{align} 
			G_{0,4}^{3,0}\left(x^2\rho^4j^2 \,\middle\vert{}\, \begin{matrix} - \\ \frac{z}{4},\, \frac{z}{4}+\frac{1}{2},\, -\frac{z}{4};\, \frac{1}{2}-\frac{z}{4} \end{matrix} \right) =  \frac{1}{2\pi i}\int_{(L)}\frac{\Gamma\left(\frac{z}{4}-s\right) \Gamma\left(\frac{z}{4}-s+\frac{1}{2}\right) \Gamma\left(-\frac{z}{4}-s\right)  }
			{  \Gamma\left(s+\frac{z}{4}+\frac{1}{2}\right)  }\left(x^2\rho^4j^2
			\right)^{s}\,ds, \label{pp21}
		\end{align}
		where $\Re(s)<-\frac{1}{2}\pm\Re\left(\frac{z}{4}\right)$.  Using the fact that $\sigma_{\mathbb{Q},z}(n)=\sigma_z(n)$ and \eqref{pp21} together in    \eqref{omega_k square} yields
		\begin{align} 
			\Omega^\rho_\mathbb{Q} (x,z)=\Omega_{\rho}(x,z)
			&= \sum_{j=1}^{\infty}\frac{\sigma_{-z}(j)}{j^{-\frac{z}{2}}}\frac{1}{2\pi i}\int_{(c)}\frac{\Gamma\left(\frac{z}{4}-s\right) \Gamma\left(\frac{z}{4}-s+\frac{1}{2}\right) \Gamma\left(-\frac{z}{4}-s\right)  }
			{  \Gamma\left(s+\frac{z}{4}+\frac{1}{2}\right)  }\left(x^2\rho^4j^2
			\right)^{s}\,ds.\label{pp20}
		\end{align}

		We isolate the integral over $s$, denoting it as $I(x, j)$:
		\begin{align*}
			I(x, j) &= \frac{1}{2\pi i}\int_{(c)}\frac{\Gamma\left(\frac{z}{4}-s\right)\Gamma\left(\frac{z}{4}-s+\frac{1}{2}\right)\Gamma\left(-\frac{z}{4}-s\right)}{\Gamma\left(s+\frac{z}{4}+\frac{1}{2}\right)}\left(x^2\rho^4j^2\right)^{s}\,ds.
		\end{align*}
		By invoking the duplication formula \eqref{duplication} and reflection formula \eqref{gamma-reflection} in the above integral, we get
		\begin{align*}
			I(x, j) &= \frac{1}{2\pi i}\int_{(L)} 2^{2+4s} \Gamma\left(\frac{z}{2}-2s\right)\Gamma\left(-\frac{z}{2}-2s\right)\cos\left(\pi\left(s+\frac{z}{4}\right)\right) \left(x^2\rho^4j^2\right)^{s}\,ds.
		\end{align*}
		The substituting $s=-s/2$ into the above equation, we obtain
		\begin{align*}
			I(x, j) & = \frac{2}{2\pi i}\int_{(c)}  \Gamma\left(s+\frac{z}{2}\right)\Gamma\left(s-\frac{z}{2}\right)\cos\left(\frac{\pi}{2}\left(s-\frac{z}{2}\right)\right)(4\rho^2jx)^{-s}\,ds.
		\end{align*}
		where $\Re(s)=c>1\pm\Re\left(\frac{z}{2}\right)$.
		Using the inverse mellin transform  \cite[Equation 4.3]{dixitgupta2} 
		\begin{align}
			\int_{0}^{\infty} x^{s-1} &\left(e^{\pi i z/4}K_{z}\left(4 \rho e^{\frac{\pi i}{4}}\sqrt{j x}\right)+e^{-\pi i z/4}K_{z}\left(4 \rho{e^{-\frac{\pi i}{4}}} \sqrt{j x}\right)
			\right) dx\nonumber\\
			&	= \frac{1}{(2\rho\sqrt{j})^{2s}} 
			\Gamma\!\left(s + \frac{z}{2}\right)
			\Gamma\!\left(s - \frac{z}{2}\right)
			\cos\!\left(\frac{\pi}{2}\left(s - \frac{z}{2}\right)\right)\nonumber,
		\end{align}
		we have
		\begin{align*} 
			I(x, j) &= 2\left(e^{\pi i z/4}K_{z}\left(4 \rho e^{\frac{\pi i}{4}}\sqrt{j x}\right)+e^{-\pi i z/4}K_{z}\left(4 \rho{e^{-\frac{\pi i}{4}}} \sqrt{j x}\right)\right).
		\end{align*}
		Thus by substituting $I(x,j)$ in \eqref{pp20}, we get
		\begin{align*}
			\Omega_{\rho}(x,z) &= 2\sum_{j=1}^{\infty}\sigma_{-z}(j)j^{\frac{z}{2}}\left(e^{\frac{\pi iz}{4}}K_{z}(4\rho\epsilon\sqrt{jx}) + e^{-\frac{\pi iz}{4}}K_{z}(4\rho\overline{\epsilon}\sqrt{jx})\right).
		\end{align*}
		Finally by invoking result \eqref{zeta(2m)}, we prove our corollary.
	\end{proof}

	\begin{proof}[\textbf{Theorem \textup{\ref{zetasquare thm k z=0}}}][]
		
		Taking the limit $z\to 0$ in \eqref{main eqn K z}, we obtain the finite sum appearing on the right-hand side of \eqref{zetasquare K z=0} by invoking \eqref{zeta(2m)}. Thus, it remains only to  show that
		
		\begin{align}
			\lim_{z\to 0}&\left\lbrace\left( \frac{\alpha}{\pi^d} \right)^{-z}\frac{\zeta_{\mathbb{K}}(1-z)\zeta_{\mathbb{K}}(1+2m+z)}{\cos\frac{\pi z}{2}}+\left( \frac{\alpha}{\pi^d} \right)^{z}\zeta_{\mathbb{K}}(1+z)\zeta_{\mathbb{K}}(1+2m-z)\right\rbrace\nonumber
			\\
			&=2\zeta_\mathbb{K}(2m+1)\left(\gamma_0(\mathbb{K})+H\log\frac{\alpha}{\pi^d}-H\frac{\zeta_\mathbb{K}'(2m+1)}{\zeta_\mathbb{K}(2m+1)}
			\right).\label{pp30}
		\end{align}
		To do that, we need the following  expansions in $z\to 0$:
		\begin{align}
			\zeta_\mathbb{K}(2m+1\pm z)&=\zeta_\mathbb{K}(2m+1)\pm z\zeta_\mathbb{K}'(2m+1)+O_m(|z|^2),\nonumber \\
			\left(\frac{\alpha}{\pi}\right)^{z}& =1+z\log\left(\frac{\alpha}{\pi^d}
			\right)+O_\alpha(|z|^2),\nonumber \\
			\zeta_\mathbb{K}(1\pm z)&=\pm\frac{H}{z}+\gamma_0(\mathbb{K})+O(|z|),\nonumber\\
			\sec(z)&=1+O(|z|^2).\nonumber
		\end{align}
		Therefore, as $z\to 0$, we get
		\begin{align}
			\left( \frac{\alpha}{\pi^d} \right)^{z}&\zeta_{\mathbb{K}}(1+z)\zeta_{\mathbb{K}}(1+2m-z)\nonumber \\
			&=\frac{H}{z}\zeta_\mathbb{K}(2m+1)+\zeta_\mathbb{K}(2m+1)\left(\gamma_0(\mathbb{K})+H\log\frac{\alpha}{\pi^d}-H\frac{\zeta_\mathbb{K}'(2m+1)}{\zeta_\mathbb{K}(2m+1)}
			\right)+O(|z|),\label{pp31} 
		\end{align}
		and
		\begin{align}
			\left( \frac{\alpha}{\pi^d} \right)^{-z}&\frac{\zeta_{\mathbb{K}}(1-z)\zeta_{\mathbb{K}}(1+2m+z)}{\cos\frac{\pi z}{2}}\nonumber \\
			&=-\frac{H}{z}\zeta_\mathbb{K}(2m+1)+\zeta_\mathbb{K}(2m+1)\left(\gamma_0(\mathbb{K})+H\log\frac{\alpha}{\pi^d}-H\frac{\zeta_\mathbb{K}'(2m+1)}{\zeta_\mathbb{K}(2m+1)}
			\right)+O(|z|).\label{pp32}
		\end{align}
		hence adding them and takinge $z\to 0$ we will have the followings:
		\begin{align}
			\lim_{z\to 0}&\left\lbrace\left( \frac{\alpha}{\pi^d} \right)^{-z}\frac{\zeta_{\mathbb{K}}(1-z)\zeta_{\mathbb{K}}(1+2m+z)}{\cos\frac{\pi z}{2}}+\left( \frac{\alpha}{\pi^d} \right)^{z}\zeta_{\mathbb{K}}(1+z)\zeta_{\mathbb{K}}(1+2m-z)\right\rbrace.\nonumber \\
			&\hspace{4cm}=2\zeta_\mathbb{K}(2m+1)\left(\gamma_0(\mathbb{K})+H\log\frac{\alpha}{\pi^d}-H\frac{\zeta_\mathbb{K}'(2m+1)}{\zeta_\mathbb{K}(2m+1)}
			\right).\nonumber
		\end{align}
		Finally, adding \eqref{pp31} and \eqref{pp32} and then 
		letting $z\to 0$, we prove the limit \eqref{pp30}, 
		which completes the proof of the required result.

	\end{proof}

	Several further results follow from Theorem \ref{zetasquareeqn z}  
	In order to state these results, we first define an auxiliary 
	function associated with $\Omega_{\pi}^p(x,z)$:
	\begin{align}\label{aux func}
		\Delta_\mathbb{K}^{\pm} (x,z) :=\Omega_{\mathbb{K}}^\pi(n,z) \pm 	\Omega_{\mathbb{K}}^\pi(n,-z).
	\end{align}
	To state subsequent results, we first go through the  following lemma, which provides another representation of $	\Delta_\mathbb{K}^{\pm} (x,z)$.
	\begin{lemma}\label{aaa} For an arbitrary number field $\k$, we have
		\begin{align*}
			\Delta_\mathbb{K}^{\pm} (x,z) =2\cos&\left(\frac{\pi(z + 1 \mp 1)}{4}\right)\frac{\pi^{d-1}}{D_\mathbb{K}}\sum_{j=1}^{\infty}\frac{\sigma_{\mathbb{K},-z}(j)}{j^{-\frac{z}{2}}}\nonumber\\
			&\times G_{1,4d+1}^{2d+2,0}	\left(
			\frac{x^2\pi^4j^2}{D_\mathbb{K}^4}
			\,\middle\vert\,
			\begin{matrix}
				\left(\tfrac{3\mp1}{4}\right)_{1}\\[3pt]
				\begin{aligned}
					&\left(\tfrac{z}{4}\right)_{r_1+r_2},
					\left(\tfrac{z}{4}+\tfrac{1}{2}\right)_{r_2+1},\left(-\tfrac{z}{4}\right)_{r_1+r_2},
					\left(\tfrac{1}{2}-\tfrac{z}{4}\right)_{r_2+1};\\[3pt]
					&\left(\tfrac{1}{2}+\tfrac{z}{4}\right)_{r_1+r_2-1},
					\left(\tfrac{z}{4}\right)_{r_2},\left(\tfrac{1}{2}-\tfrac{z}{4}\right)_{r_1+r_2-1},
					\left(-\tfrac{z}{4}\right)_{r_2},\left(\tfrac{3\mp1}{4}\right)_{1}
				\end{aligned}
			\end{matrix}
			\right).
		\end{align*}
	\end{lemma}
	\begin{proof}[\textbf{Lemma \textup{\ref{aaa}}}][]
		Using the definition of Meijer G-function  \eqref{meijerG} in \eqref{omega_k square}, we get
		\begin{align}\label{l1}
			\Delta_\mathbb{K}^{+} (x,z)=\frac{\pi^{d-1}}{D_\mathbb{K}}&\sum_{j=1}^{\infty}\frac{\sigma_{\mathbb{K},-z}(j)}{j^{-\frac{z}{2}}}\frac{1}{2\pi i}\int_{(c)}\frac{\left(\Gamma\left(\frac{z}{4}-s+\frac{1}{2}\right)\Gamma\left(-\frac{z}{4}-s+\frac{1}{2}\right)\right)^{r_2}\Gamma\left(\frac{z}{4}-s \right)^{r_1+r_2}}
			{\left(\Gamma\left(s-\frac{z}{4}+1\right)\Gamma\left(s+\frac{z}{4}+1\right)\right)^{r_2}\Gamma\left(s-\frac{z}{4}+\frac{1}{2}\right)^{r_1+r_2}}\nonumber\\
			&\times \frac{  \Gamma\left(-\frac{z}{4}-s \right)^{r_1+r_2}}
			{\Gamma\left(s+\frac{z}{4}+\frac{1}{2}\right)^{r_1+r_2}}
			\left(      \frac{ \Gamma\left(\frac{z}{4}-s+\frac{1}{2}\right)}{\Gamma\left(s-\frac{z}{4}+\frac{1}{2}\right)^{-1} } +\frac{\Gamma\left(-\frac{z}{4}-s+\frac{1}{2}\right) }{\Gamma\left(s+\frac{z}{4}+\frac{1}{2}\right)^{-1}}\right)
			\left(	\frac{x^2\rho^4j^2}{D_\mathbb{K}^4}\right)^sds.
		\end{align}
		By invoking reflection formula \eqref{gamma-reflection} with some simplification we get 
		\begin{align}\label{l2}
			&\Gamma\left(\frac{z}{4}-s+\frac{1}{2}\right)\Gamma\left(s-\frac{z}{4}+\frac{1}{2}\right)  +\Gamma\left(-\frac{z}{4}-s+\frac{1}{2}\right)\Gamma\left(s+\frac{z}{4}+\frac{1}{2}\right)\nonumber\\
			&\quad =\frac{2\cos\left(\frac{\pi z}{4}\right) \Gamma\left(\frac{z}{4}-s+\frac{1}{2}\right)\Gamma\left(-\frac{z}{4}+s+\frac{1}{2}\right)\Gamma\left(\frac{z}{4}+s+\frac{1}{2}\right)\Gamma\left(\frac{z}{4}-s-\frac{1}{2}\right)}{\Gamma\left(s+\frac{1}{2}\right)\Gamma\left(-s+\frac{1}{2}\right)}.
		\end{align}
		By substituting \eqref{l2} in \eqref{l1}, we get 
		\begin{align}\label{l3}
			\Delta_\mathbb{K}^{+} (x,z)=2\cos&\left(\frac{\pi z}{4}\right)\frac{\pi^{d-1}}{D_\mathbb{K}}\sum_{j=1}^{\infty}\frac{\sigma_{\mathbb{K},-z}(j)}{j^{-\frac{z}{2}}}\frac{1}{2\pi i}\int_{(c)}\frac{\left(\Gamma\left(\frac{z}{4}-s+\frac{1}{2}\right)\Gamma\left(-\frac{z}{4}-s+\frac{1}{2}\right)\right)^{r_2+1}}
			{\left(\Gamma\left(s-\frac{z}{4}+1\right)\Gamma\left(s+\frac{z}{4}+1\right)\right)^{r_2}}\nonumber\\
			& \times\frac{\left(\Gamma\left(\frac{z}{4}-s \right)\Gamma\left(-\frac{z}{4}-s \right)\right)^{r_1+r_2} }{\left(\Gamma\left(s-\frac{z}{4}+\frac{1}{2}\right)\Gamma\left(s+\frac{z}{4}+\frac{1}{2}\right)\right)^{r_1+r_2-1}\Gamma\left(\frac{1}{2}-s\right)\Gamma\left(\frac{1}{2}+s\right)}
			\left(\frac{x^2\rho^4j^2}{D_\mathbb{K}^4}\right)^sds.
		\end{align}
		Similarly, following the same argument, we obtain the result for $	\Delta_\mathbb{K}^{-} (x,z)$, as given below
		\begin{align}\label{l4}
			\Delta_\mathbb{K}^{-} (x,z)=-2\sin\left(\frac{\pi z}{4}\right)\frac{\pi^{d-1}}{D_\mathbb{K}}&\sum_{j=1}^{\infty}\frac{\sigma_{\mathbb{K},-z}(j)}{j^{-\frac{z}{2}}}\frac{1}{2\pi i}\int_{(c)}\frac{\left(\Gamma\left(\frac{z}{4}-s+\frac{1}{2}\right)\Gamma\left(-\frac{z}{4}-s+\frac{1}{2}\right)\right)^{r_2+1}}
			{\left(\Gamma\left(s-\frac{z}{4}+1\right)\Gamma\left(s+\frac{z}{4}+1\right)\right)^{r_2}}\nonumber\\
			& \times\frac{\left(\Gamma\left(\frac{z}{4}-s \right)\Gamma\left(-\frac{z}{4}-s \right)\right)^{r_1+r_2} }{\left(\Gamma\left(s-\frac{z}{4}+\frac{1}{2}\right)\Gamma\left(s+\frac{z}{4}+\frac{1}{2}\right)\right)^{r_1+r_2-1}\Gamma\left( 1-s\right)\Gamma\left( s\right)}
			\left(\frac{x^2\rho^4j^2}{D_\mathbb{K}^4}\right)^sds.
		\end{align}
		Finally, applying the definition of the Meijer $G$-function to \eqref{l3} and \eqref{l4}, and combining the resulting expressions, we obtain the result.
	\end{proof}
	With the notation and definitions established above, we proceed to derive further consequences of \eqref{main theorem K z}.
	\begin{corollary}\label{coek10}
		For $z \neq 0,\pm 2,2\ell+1$ and general number filed $\k$
		\begin{align*} 
			\sum_{n=1}^{\infty}&
			\sigma_{\k,-z}(n)\,
			n^{1+\frac{z}{2}}
			\Lambda_\mathbb{K}^{+}(n,z)\nonumber\\
			&=
			-\frac{H}{2}\zeta_\mathbb{K}(-1)\left(1+\sec\left(\frac{\pi z}{2}\right)\right)\left( \zeta_\mathbb{K}(-1-z)\zeta_\mathbb{K}(1+z)+ \zeta_\mathbb{K}(-1+z)\zeta_\mathbb{K}(1-z)\right)\nonumber\\
			&\hspace{5cm} - \pi^{ 2d-3}\zeta_\mathbb{K}^2(0)\zeta_\mathbb{K}(-z)\zeta_\mathbb{K}(z).
		\end{align*}
		The following results are obtained by considering two distinct 
		cases for the number field $\mathbb{K}$:
		\begin{enumerate}
			\item If $\mathbb{K}$ is not totally real, we have
			\begin{align*} 
				\sum_{n=1}^{\infty}
				\sigma_{\k,-z}(n)\,
				n^{1+\frac{z}{2}}
				\Lambda_\mathbb{K}^{+}(n,z)=
				- \pi^{ 2d-3}\zeta_\mathbb{K}^2(0)\zeta_\mathbb{K}(-z)\zeta_\mathbb{K}(z).
			\end{align*}
			
			\item If $\mathbb{K}$ is neither totally real nor imaginary 
			quadratic, we obtain
			\begin{align*} 
				\sum_{n=1}^{\infty}
				\sigma_{\k,-z}(n)
				n^{1+\frac{z}{2}}
				\Lambda_\mathbb{K}^{+}(n,z)=0.
			\end{align*}
			
		\end{enumerate}
	\end{corollary}
	\begin{proof}[\textbf{Corollary \textup{\ref{coek10}}}][]
		Taking $\alpha=\beta=\pi^d$ and $m=-1$ in Theorem \ref{main theorem K z}, and recalling \eqref{aux func} with $\sigma_{\k,z}=k^{-z}\sigma_{\k,-z}$, we get
		\begin{align*}
			\sum_{n=1}^{\infty}&
			\sigma_{\k,-z}(n)\,
			n^{1+\frac{z}{2}}
			\Omega_\mathbb{K} (n,z)+\sum_{n=1}^{\infty}
			\sigma_{\k,z}(n)\,
			n^{1-\frac{z}{2}}
			\Omega_\mathbb{K} (n,-z)=\sum_{n=1}^{\infty}
			\sigma_{\k,-z}(n)\,
			n^{1+\frac{z}{2}}
			\Lambda_\mathbb{K}^{+}(n,z).
		\end{align*}
		Therefore, further simplifications proves the result.
	\end{proof}
 
	\begin{corollary}\label{cork11}	The following identities hold for the arbitrary number field 
		
		\begin{enumerate}
			\item[(i)] Suppose that $\zeta_\mathbb{K}(z)$ vanishes at a non-trivial zero $\omega$. Then,
			\begin{align*} 
				\sum_{n=1}^{\infty}
				\sigma_{\k,-\omega}(n)
				n^{1+\frac{\omega}{2}}
				\Lambda_\mathbb{K}^{+}(n,\omega)
				=-\frac{H\zeta_\mathbb{K}(-1) }{2\pi^{\omega(d-1)}}
				\left(
				1+\sec\!\left(\frac{\pi\omega}{2}\right)
				\right)
				\zeta_\mathbb{K}(-1-\omega)\zeta_\mathbb{K}(1+\omega).
			\end{align*}
			\item[(ii)] For every positive integer $k$, 
			\begin{align*} 
				\sum_{n=1}^{\infty}
				\sigma_{\k,4k}(n)
				n^{1-2k}
				\Lambda^{+}_\mathbb{K}(n,-4k)
				&=
				-H\zeta_{\mathbb{K}}(-1)
				\left(\zeta_\mathbb{K}(-1+4k)\zeta_\mathbb{K}(1-4k)+\zeta_\mathbb{K}(-1-4k)\zeta_\mathbb{K}(1+4k)\right).
			\end{align*}
		\end{enumerate}
		If $\k$ is not totally real, the above identites give the following results:
		\begin{enumerate}
			\item[(i)] Suppose that $\zeta_\mathbb{K}(z)$ vanishes at a non-trivial zero $\omega$. Then,
			\begin{align*} 
				\sum_{n=1}^{\infty}
				\sigma_{\k,-\omega}(n)
				n^{1+\frac{\omega}{2}}
				\Lambda_\mathbb{K}^{+}(n,\omega)
				=0.
			\end{align*}
			\item[(ii)] For every positive integer $k$, 
			\begin{align*} 
				\sum_{n=1}^{\infty}
				\sigma_{\k,4k}(n)
				n^{1-2k}
				\Lambda^{+}_\mathbb{K}(n,-4k)=0.
			\end{align*}
		\end{enumerate}
	\end{corollary}
	\begin{proof}[\textbf{Corollary \textup{\ref{cork11}}}][]
		Let $z=\omega$ is the non-trivial zero of $\zeta_\k(z)$ then by functional equation \eqref{dedakind functional}, it easy to see that $\zeta_\k(1-\omega)=0.$ Substituting this into Corollary \ref{coek10}, we obtain the first part of the result.
		
		For the second part, taking $z=-4k$ for positive integer $k$ in Corollary \ref{coek10}, we obtain the result by using the fact that $\zeta_{\mathbb{K}}(-4k)=0$.
	\end{proof}

	\begin{proof}[\textbf{Corollary \textup{\ref{zetasquare thm k=Qz=0}}}][]
		By taking $\k=\mathbb{Q}$ in \eqref{zetasquare K z=0} and using the relation \eqref{zeta(2m)}, we get  the finite sum on the right-hand side of \eqref{zetasquaredeqn z=0}. By invoking \eqref{omega k=q}, it is easy to see that \eqref{omega z} gives \eqref{omega} in $z\to 0$. This completes the proof.
	\end{proof}

	\begin{proof}[\textbf{Theorem \textup{\ref{thm k z=0, k}}}][]
		Letting $\alpha=\beta=\pi^d$	 and replacing $m$ with $m=2m+1$ in in \eqref{zetasquare K z=0}, we get the result.
	\end{proof}

	\begin{proof}[\textbf{Theorem \textup{\ref{c1}}}][]
		Let $m$ as the positive integer  and replace $m=-1-m$ in Theorem \ref{zetasquare thm k z=0}. Note that the finite sum  for this case  vanishes, and upon simplification, we obtain the result.
	\end{proof}

	\begin{proof}[\textbf{Theorem \textup{\ref{cc2}}}][] By invoking \eqref{ded zero} in Theorem \ref{c1}, yields the result.
		
	\end{proof}
	\begin{proof}[\textbf{Corollary \textup{\ref{cc3}}}][]
		Let $\alpha=\beta=\pi^d$ and $m$ as positive even integer in Theorem \ref{c1}, yields the result.
	\end{proof}
	\begin{proof}[\textbf{Theorem \textup{\ref{c5}}}][]
		On setting  $m=-1$ in  Theorem \ref{zetasquare thm k z=0}, gives the result.
	\end{proof}
	
	\begin{proof}[\textbf{Theorem \textup{\ref{cc4}}}][]
		By taking $\alpha=\beta=\pi^d$ in Theorem \ref{cc3}, proves the result.
	\end{proof}

	\begin{proof}[\textbf{Theorem \textup{\ref{t3}}}][]
		Le $m=-m$, $m\in \mathbb{N}/\{1\}$ in Theorem \ref{main theorem K z}. In this case, the finite sum in RHS of \eqref{main eqn K z} vanishes, and simplification proves the  result.
	\end{proof}
	
	\begin{proof}[\textbf{Theorem \textup{\ref{z=-2m-1 thmp}}}][]
		For $m \in \mathbb{Z}$ with $m < -1$, and set $z = -2m - 1$, it is easy to see that 
		$$
		\zeta_\mathbb{K}(2m+1-z)=0=\zeta_\mathbb{K}(1-z),\ \zeta_\mathbb{K}(1+z)=\zeta_\mathbb{K}(-2m),\ \text{and}\ \zeta_p(2m+1+z)=\zeta_\mathbb{K}(0).
		$$
		Applying the functional equation\eqref{dedakind functional}, we obtain the following limits:
		
		$$\lim_{z \to -2m-1} \frac{\zeta_\mathbb{K}(1-z)}{\cos\left(\frac{\pi z}{2}\right)} =D_\mathbb{K}^{-2m - \frac{3}{2}} \, 2^{d(2m+2)} \, \pi^{d(2m+1)} \, \big((-2m-2)!\big)^d \, (-1)^{r_2(m+1)} \, \zeta_\mathbb{K}(-2m-1), 
		$$
		and
		$$\lim_{z \to -2m-1} \frac{\zeta_\mathbb{K}(2m+1-z)}{\cos\left(\frac{\pi z}{2}\right)} = D_\mathbb{K}^{-4m - \frac{3}{2}} \, 2^{d(4m+2)} \, \pi^{d(4m+1)} \, \big((-4m-2)!\big)^d \, (-1)^{m+r_2} \, \zeta_\mathbb{K}(-4m-1).$$
		Substituting these identities and conditions on $m$ into Theorem \ref{main theorem K z}, we obtain
		\begin{align*}
			\alpha^{-2m}&\sum_{n=1}^{\infty}\frac{\sigma_{\k,2m+1}(n)n^{\frac{-2m-1}{2}} \Omega_{\mathbb{K}}^\alpha(n,-2m-1)}{n^{2m+1}}-(-\beta^2)^{-m}\sum_{n=1}^{\infty}\frac{\sigma_{\k,-2m-1}(n)n^{\frac{2m+1}{2}} \Omega_{\mathbb{K}}^\alpha(n,2m+1)}{n^{2m+1}}\\
			&\hspace{-0.5cm}= \frac{H 2^{d-1}\zeta_{\mathbb{K}}(2m+1)}{D_\mathbb{K}^{2m+3/2}}\left\{  \left(\frac{\beta}{(2\pi)^d}\right)^{-4m-1}  \, \frac{\pi^{d(2m+1)}}{D_\mathbb{K}^{2m}} \, \big((-4m-2)!\big)^d \, (-1)^{r_2}\zeta_\mathbb{K}(-2m) \zeta_\mathbb{K}(-4m-1) \right.\\
			&\left.	\hspace{5cm}-\alpha\,2^{d(2m+1)}  \big((-2m-2)!\big)^d \, (-1)^{r_2(m+1)} \,\zeta_\mathbb{K}(0) \zeta_\mathbb{K}(-2m-1)\right\}.\nonumber
		\end{align*}
		Finally, replacing $m$ by $-m$ and using the fact that $\sigma_{\k,-z}(n)=n^{-z}	\sigma_{\k,z}(n)$, we obtain the required identity for $m>1$.
		 
	\end{proof}

	\begin{proof}[\textbf{Theorem \textup{\ref{z3 thm}}}][]
		An equivalent expression of \eqref{main eqn K z} is given by
		\begin{align}
			&	(\alpha^2)^{-m}\left\{\sum_{n=1}^{\infty}\frac{\sigma_{\k,-z}(n)n^{\frac{z}{2}} \Omega_{\mathbb{K}}^\alpha(n,z)}{n^{2m+1}}\right\} -(-\beta^2)^{-m}\left\{\sum_{n=1}^{\infty}\frac{\sigma_{\k,z}(n)n^{-\frac{z}{2}} \Omega_{\mathbb{K}}^\beta(n,-z)}{n^{2m+1}}\right\}\nonumber\\
			&= \frac{H}{2}\zeta_\mathbb{K}(2m+1)\bigg\{\pi^{dz}\zeta_\mathbb{K}(2m+1+z)\zeta_\mathbb{K}(1-z)\left((-1)^{m}\beta^{-z-2m} - \frac{\alpha^{-z-2m}}{\cos(\frac{\pi z}{2})}\right) \nonumber \\
			&\quad + \pi^{-dz}\zeta_\mathbb{K}
			(2m+1-z)\zeta_\mathbb{K}(1+z)\left(\frac{(-1)^{m}\beta^{z-2m}}{\cos(\frac{\pi z}{2})} - \alpha^{z-2m}\right)\bigg\} \nonumber \\
			&-	\pi^{-2md -1 }\sum_{k=0}^{m+1}\left(-1\right)^{k}\zeta_{\mathbb{K}}(2 + 2m - 2k - z)\zeta_{\mathbb{K}}(2m-2k+2)\zeta_{\mathbb{K}}(2k+z)\zeta_{\mathbb{K}}(2k) \left(\frac{\alpha}{\beta}\right)^{2k - m - 1 + \frac{z}{2}}.\label{ppz41}
		\end{align}
		The series on the left-hand side of \eqref{z3 eqn} is obtained directly from the left-hand side of \eqref{ppz41} in the limit $z\to2m$. We now evaluate the following   limits arising from the right-hand side of \eqref{ppz41}
		\begin{align}\label{z32}
			\lim_{z\to 2m} \pi^{dz}\zeta_{\mathbb{K}}(2m+1+z)\zeta_{\mathbb{K}}(1-z) & \left((-1)^{m}\beta^{-z-2m} -\frac{ \alpha^{-z-2m}}{\cos(\frac{\pi z}{2})}\right) \nonumber \\
			&= (-1)^{m+1}\pi^{2dm}(\alpha^{-4m}-\beta^{-4m})\zeta_{\mathbb{K}}(4m+1)\zeta_{\mathbb{K}}(1-2m).
		\end{align}
		Next, we use the Laurent expansion \eqref{dedekind_laurent} of $\zeta_\k(2m+1-z)$ about $z=2m$. Hence
		\begin{align}\label{z33}
			\lim_{z\to 2m} & \pi^{-dz}\zeta_{\mathbb{K}}(2m+1-z)\zeta_{\mathbb{K}}(1+z)\left(\frac{(-1)^{m}\beta^{z-2m}}{\cos(\frac{\pi z}{2})} - \alpha^{z-2m}\right) \nonumber \\
			&= \pi^{-2dm}\zeta_{\mathbb{K}}(2m+1)\lim_{z\to 2m} \left(\frac{1}{2m-z} +   \gamma_0(\mathbb{K})+\mathcal{O}\left(|z-2m|\right) \right)\left(\frac{(-1)^{m}\beta^{z-2m}}{\cos(\frac{\pi z}{2})} - \alpha^{z-2m}\right) \nonumber \\
			&= \pi^{-2dm}\zeta_{\mathbb{K}}(2m+1)\lim_{z\to 2m} \frac{1}{2m-z}\left(\frac{(-1)^{m}\beta^{z-2m}}{\cos(\frac{\pi z}{2})} - \alpha^{z-2m}\right) \nonumber \\
			&= \frac{1}{\pi^{2dm}}\zeta_{\mathbb{K}}(2m+1)\log\left(\frac{\alpha}{\beta}\right).
		\end{align}		
		On the right-hand side of \eqref{ppz41}, the finite sum simplifies to two terms for $m>0$, since only the contributions comes from $j=0$ and $j=1$. Evaluating these terms and using \eqref{z32} and \eqref{z33}, we get
		$
		\pi^{-2md-1}\zeta_{\mathbb{K}}(0)\zeta_{\mathbb{K}}(2)\zeta_{\mathbb{K}}(2m)\zeta_{\mathbb{K}}(2m+2)
		\left(   \frac{\alpha}{\beta}-\frac{\beta}{\alpha} \right).
		$
		whereas  for $m\leq -1$, the sum vanishes, as each of its terms is zero.
	\end{proof}

	\begin{proof}[\textbf{Theorem \textup{\ref{z4 thm }}}][]
		Let $m=-1$   in and then take $z\to -1$ in Theorem \ref{main eqn K z},  we first  evaluate the following limits  
		\begin{align}\label{z41}
			\lim_{z\to-1}&\left(\frac{\alpha^2}{2}H\zeta_{\mathbb{K}}(-1)\left(\left( \frac{\alpha}{\pi^d} \right)^{z}\zeta_{\mathbb{K}}(1+z)\zeta_{\mathbb{K}}(-1-z)+\left( \frac{\alpha}{\pi^d} \right)^{- z}\frac{\zeta_{\mathbb{K}}(1-z)\zeta_{\mathbb{K}}(-1+z)}{\cos\left( \frac{\pi z}{2} \right)}
			\right)\right)\nonumber\\
			&=\frac{H}{2}\zeta_{\mathbb{K}}(-1)\left(\alpha\pi^d\zeta_{\mathbb{K}}^2(0) +\frac{2\alpha^3}{\pi^{d+1}}  \zeta_{\mathbb{K}}(2)\zeta_{\mathbb{K}}'(-2)
			\right), 
		\end{align}
		and
		\begin{align}\label{z42}
			L=\lim_{z\to-1}&\left\{-\frac{\beta^2}{2}H\zeta_{\mathbb{K}}(-1)\left(\left( \frac{\beta}{\pi^d} \right)^{-z}\zeta_{\mathbb{K}}(1-z)\zeta_{\mathbb{K}}(-1+z)+\left( \frac{\beta}{\pi^d} \right)^{ z}\frac{\zeta_{\mathbb{K}}(1+z)\zeta_{\mathbb{K}}(-1-z)}{\cos\left( \frac{\pi z}{2} \right)}
			\right)\right.\nonumber\\
			&\left.\hspace{5cm}-\pi^{2d-1}\left(\frac{\alpha}{\beta}\right)^{\frac{z}{2}}\zeta_\mathbb{K}^2(0)\zeta_{\mathbb{K}}(-z)\zeta_{\mathbb{K}}(z)\right\}\nonumber\\
			=\lim_{z\to-1}&\left\{-\frac{\beta^2}{2}H\zeta_{\mathbb{K}}(-1)\left(\left( \frac{\beta}{\pi^d} \right)^{ z}\frac{\zeta_{\mathbb{K}}(1+z)\zeta_{\mathbb{K}}(-1-z)}{\cos\left( \frac{\pi z}{2} \right)}
			\right)-\pi^{2d-1}\left(\frac{\alpha}{\beta}\right)^{\frac{z}{2}}\zeta_\mathbb{K}^2(0)\zeta_{\mathbb{K}}(-z)\zeta_{\mathbb{K}}(z)\right\}.
		\end{align}
		As $z\to -1$, we use the following Laurent series expansion
		\begin{align*}
			\frac{1}{\cos\!\left(\dfrac{\pi z}{2}\right)}
			&= \frac{(2/\pi)}{z+1} + O(|z+1|), \\
			\zeta_{\mathbb{K}}(-z) &= -\frac{H}{z+1} +\gamma_0(\mathbb{K})+ O(|z+1|).
		\end{align*}
		Hence by substituting the above Laurent series expansions in \eqref{z42}, we have
		\begin{align}\label{z43}
			L = -L_1 -\pi^{2d-1}\gamma_0(\mathbb{K})\left(\frac{\alpha}{\beta}\right)^{-\frac{1}{2}}\zeta_{\mathbb{K}}^2(0)\zeta_{\mathbb{K}}(-1),
		\end{align}
		
		where
		\begin{align*}
			L_1 &= \lim_{z\to -1} \frac{H}{(z+1)}
			\left\{\pi^{2d-1}\left(\frac{\alpha}{\beta}\right)^{\frac{z}{2}}\zeta_{\mathbb{K}}^2(0)\zeta_{\mathbb{K}}(z)
			-\frac{\beta^2}{\pi}
			\zeta_\mathbb{K}(-1)\left(\frac{\beta}{\pi^d}\right)^{z}\zeta_{\mathbb{K}}(1+z)\zeta_{\mathbb{K}}(-1-z)\right\}\nonumber\\
			&=\lim_{z\to -1} H\left\{\frac{\pi^{2d-1}}{2}  \ln\left(\frac{\alpha}{\beta}\right)\left(\frac{\alpha}{\beta}\right)^{\frac{z}{2}}\zeta_{\mathbb{K}}^2(0)\zeta_{\mathbb{K}}(z)+\pi^{2d-1}\left(\frac{\alpha}{\beta}\right)^{\frac{z}{2}}\zeta_{\mathbb{K}}^2(0)\zeta'_{\mathbb{K}}(z)\right.\nonumber\\
			&\left.-\frac{\beta^2 \zeta_\mathbb{K}(-1)}{\pi}
			\ln\left(\frac{\beta}{\pi^d}\right)\left(\frac{\beta}{\pi^d}\right)^{z}\zeta_{\mathbb{K}}(1+z)\zeta_{\mathbb{K}}(-1-z)-\frac{\beta^2}{\pi}
			\zeta_\mathbb{K}(-1)\left(\frac{\beta}{\pi^d}\right)^{z}\zeta_{\mathbb{K}}'(1+z)\zeta_{\mathbb{K}}(-1-z)\right.\nonumber\\
			&\left.\hspace{7cm}+\frac{\beta^2}{\pi}
			\zeta_\mathbb{K}(-1)\left(\frac{\beta}{\pi^d}\right)^{z}\zeta_{\mathbb{K}}(1+z)\zeta_{\mathbb{K}}'(-1-z)
			\right\}\nonumber\\
			&=H\beta\pi^{d-1}\zeta_{\mathbb{K}}^2(0)\left( \ln\left(\frac{\alpha}{\beta}\right)  \zeta_{\mathbb{K}}(-1)-\zeta_{\mathbb{K}}'(-1)\right).
		\end{align*}
		Substituting this limit into \eqref{z43}, we obtain
		\begin{align}\label{z44}
			L&=H\beta\pi^{d-1}\zeta_{\mathbb{K}}^2(0)\left( \ln\left(\frac{\alpha}{\beta}\right)  \zeta_{\mathbb{K}}(-1)-\zeta_{\mathbb{K}}'(-1)\right)-\beta\pi^{d-1}\gamma_0(\mathbb{K})\zeta_{\mathbb{K}}^2(0)\zeta_{\mathbb{K}}(-1).
		\end{align}
		Finally, substituting \eqref{z41} and \eqref{z44} into \eqref{main eqn K z}, we prove the  result.
	\end{proof}

	\begin{theorem}\label{odd eta thm z m=1}
		
		For $z\neq 0,\pm1$ and $\alpha,\beta>0$ with $\alpha\beta=\pi^{2d}$, the following identity holds for arbitrary number field $\k$:

		\begin{align}\label{main m=0}
			&\sum_{n=1}^{\infty}\frac{\sigma_{\k,-z}(n)n^{\frac{z}{2}} \Omega_{\mathbb{K}}^\alpha(n,z)}{n}  - \sum_{n=1}^{\infty}\frac{\sigma_{\k,z}(n)n^{-\frac{z}{2}} \Omega_{\mathbb{K}}^\beta(n,-z)}{n} \nonumber\\
			& =	\frac{\zeta_\mathbb{K}(0)\zeta_\mathbb{K}(2)}{\pi^d}\left(\frac{\alpha}{\beta}\right)^{\frac{z}{2}} 
			\left[\frac{\alpha}{\beta}
			\zeta_\mathbb{K}(-z)\zeta_\mathbb{K}(2+z)
			-\frac{\beta}{\alpha}
			\zeta_\mathbb{K}(z)\zeta_\mathbb{K}(2-z)
			\right]\nonumber\\
			&	\hspace{1cm}+ \frac{H^2}{2}\left(\frac{\alpha}{\beta}\right)^{-\frac{z}{2}} \left[ \frac{d}{dz}\left\{\left(\left(\frac{\alpha}{\beta}\right)^{z}-\sec\left(\frac{\pi z}{2}\right)\right)\zeta_\mathbb{K}(1-z)\zeta_\mathbb{K}(1+z)\right\}\right.\nonumber\\
			&\left.\hspace{6cm} + \log\left(\frac{\alpha}{\beta}\right)\sec\left(\frac{\pi z}{2}\right)\zeta_\mathbb{K}(1-z)\zeta_\mathbb{K}(1+z) \right].
		\end{align}
		
	\end{theorem}

	\begin{proof}[\textbf{Theorem \textup{\ref{odd eta thm z m=1}}}][]

		We first prove the result for $\operatorname{Re}(z) \geq 0$. 	The proof proceeds in the same methodology as the proof of Theorem \ref{main eqn K z}. Therefore, we only present an outline of the proof. We begin by representing the infinite series on the left-hand side as a Mellin integral within the vertical strip $1 + \operatorname{Re}(z/2) < c < 3 + \operatorname{Re}(z/2)$ 
		\begin{align}
			\sum_{n=1}^{\infty}&\frac{\sigma_{\k,-z}(n)n^{\frac{z}{2}} \Omega_{\mathbb{K}}^\alpha(n,z)}{n}\nonumber\\
			&\quad =\frac{1}{2\pi i} \int_{(c)} \frac{\zeta_{\mathbb{K}}(1 + s - \frac{z}{2}) \zeta_{\mathbb{K}}(1 + s + \tfrac{z}{2}) \zeta_{\mathbb{K}}(1 - s + \frac{z}{2}) \zeta_{\mathbb{K}}(1 - s - \tfrac{z}{2})}{2\cos\left( \frac{\pi}{2}(s + \tfrac{z}{2}) \right)}
			\left( \frac{\alpha^2}{\pi^{2d}} \right)^{-s} ds. \nonumber
		\end{align}

		Now, we shift the contour of integration  from the line $\operatorname{Re}(s) = c$ to  $1 + \operatorname{Re}(z/2) < \lambda < 3 + \operatorname{Re}(z/2)$. 
		
		Within the region enclosed by this rectangular contour, the integrand has simple poles at $s = \pm 1 - z/2$ and double poles at $s = \pm z/2$, arising from $ \cos\left( \frac{\pi}{2}(s + \tfrac{z}{2}) \right)$  and $\zeta_{\mathbb{K}}\left(1 \pm s \pm \frac{z}{2}\right)$ respectively.  The remaining part of the proof follows the same approach as in the proof of Theorem \ref{main eqn K z}.
	\end{proof}

	\begin{theorem}\label{odd eta thm z=0 m=1}
		For  $\alpha,\beta>0$ with $\alpha\beta=\pi^{2d}$ with the arbitrary number field $\k$, we get
		\begin{align*}
			&\sum_{n=1}^{\infty}\frac{d_\mathbb{K}(n) \Omega_{\mathbb{K}}^\alpha(n)}{n}  - \sum_{n=1}^{\infty}\frac{d_\mathbb{K}(n)  \Omega_{\mathbb{K}}^\beta(n)}{n}\nonumber\\
			&=	\frac{\zeta_\mathbb{K}^2(0)\zeta_\mathbb{K}^2(2)}{\pi^{3d}}
			\left(\alpha^2-\beta^2
			\right) 	+ \frac{H^2}{48}\log\left(\frac{\alpha}{\beta}\right)\left(48\gamma_0^2(\k)+96H\gamma_1(\k)-3H\pi^2-4H^2\log^2\left(\frac{\alpha}{\beta}\right)\right).
		\end{align*}
		
	\end{theorem}
	\begin{proof}[\textbf{Theorem \textup{\ref{odd eta thm z=0 m=1}}}][]
		We take $z\to 0$ in Theorem\ref{odd eta thm z m=1}. We only need to find the limits in the right-hands side of \eqref{main m=0}. To do  that, we use  the Laurent series expansion \eqref{dedekind_laurent}, which gives
		\begin{align*}
			\zeta_\k(1\pm z) &= \pm\frac{H}{z} + \gamma_0(\k) \mp \gamma_1(\k) z + \frac{\gamma_2(\k)}{2} z^2 + \mathcal{O}(\vert{}z\vert{}^3),
		\end{align*}
		this  yields
		\begin{align}\label{ppz21}
			\zeta_\k(1-z)\zeta_\k(1+z) = -\frac{H^2}{z^2} + \gamma_0^2(\k) + 2H\gamma_1(\k) + \mathcal{O}(\vert{}z\vert{}^2).
		\end{align}
		By the Taylor expansion of $\sec$ at $z=0$, we have
		\begin{align}\label{ppz22}
			\sec\left(\frac{\pi z}{2}\right)=1+\frac{\pi^2z^2}{8}+\mathcal{O}(|z|^4).
		\end{align}
		Hence by equation \eqref{ppz21} and \eqref{ppz22}, we have
		\begin{align}
			\zeta_\k(1-z)\zeta_\k(1+z)\sec\left(\frac{\pi z}{2}\right)=-\frac{H^2}{z^2}+\left(\gamma_0^2(\k)+2H\gamma_1(\k)-\frac{H^2\pi^2}{8}\right)+\mathcal{O}(|z|^2).\label{ppz23}
		\end{align}
		Again by   the Taylor expansion of $a^z$ at $z=0$ with \eqref{ppz22}, we get
		\begin{align}
			\left(\frac{\alpha}{\beta}\right)^z
			\zeta_\k(1-z)\zeta_\k(1+z)
			&= -\frac{H^2}{z^2}
			-\frac{H^2}{z}\log\left(\frac{\alpha}{\beta}\right)
			+\left(\gamma_0^2(\k)+2H\gamma_1(\k)
			-\frac{H^2}{2}\log^2\left(\frac{\alpha}{\beta}\right)\right)\nonumber\\
			&\quad+z\log\left(\frac{\alpha}{\beta}\right)
			\left(\gamma_0^2(\k)+2H\gamma_1(\k)
			-\frac{H^2}{6}\log^2\left(\frac{\alpha}{\beta}\right)\right)
			+\mathcal{O}(|z|^2).\label{ppz24}
		\end{align}
		Therefore, \eqref{ppz23} and \eqref{ppz24} give
		\begin{align}
			\frac{d}{dz}&\left\{\left(\left(\frac{\alpha}{\beta}\right)^{z}-\sec\left(\frac{\pi z}{2}\right)\right)\zeta_\mathbb{K}(1-z)\zeta_\mathbb{K}(1+z)\right\}\nonumber\\
			&=\frac{H^2}{z^2}\log\left(\frac{\alpha}{\beta}\right)
			+\log\left(\frac{\alpha}{\beta}\right)
			\left(\gamma_0^2(\k)+2H\gamma_1(\k)
			-\frac{H^2}{6}\log^2\left(\frac{\alpha}{\beta}\right)\right)
			+\mathcal{O}(|z|).\label{ppz25}
		\end{align}
		Now, by using  \eqref{ppz23} and \eqref{ppz25}, we get
		\begin{align}
			\lim_{z\to0}&\left(   \frac{H^2}{2}\left(\frac{\alpha}{\beta}\right)^{-\frac{z}{2}} \left[ \frac{d}{dz}\left\{\left(\left(\frac{\alpha}{\beta}\right)^{z}-\sec\left(\frac{\pi z}{2}\right)\right)\zeta_\mathbb{K}(1-z)\zeta_\mathbb{K}(1+z)\right\}\right. \right. \nonumber\\
			&\left.\left.\hspace{6cm}+ \log\left(\frac{\alpha}{\beta}\right)\sec\left(\frac{\pi z}{2}\right)\zeta_\mathbb{K}(1-z)\zeta_\mathbb{K}(1+z) \right] \right)\nonumber\\
			&=\frac{H^2}{48}\log\left(\frac{\alpha}{\beta}\right)\left(48\gamma_0^2(\k)+96H\gamma_1(\k)-3H\pi^2-4H^2\log^2\left(\frac{\alpha}{\beta}\right)\right).\label{ppz26}
		\end{align}
		Since $\alpha\beta=\pi^{2d}$, we have
		\begin{align}
			\lim_{z\to0}&\left(\frac{\zeta_\mathbb{K}(0)\zeta_\mathbb{K}(2)}{\pi^d}\left(\frac{\alpha}{\beta}\right)^{\frac{z}{2}} 
			\left[\frac{\alpha}{\beta}
			\zeta_\mathbb{K}(-z)\zeta_\mathbb{K}(2+z)
			-\frac{\beta}{\alpha}
			\zeta_\mathbb{K}(z)\zeta_\mathbb{K}(2-z)
			\right]\right)\nonumber\\
			&\qquad\qquad\qquad\qquad=	\frac{\zeta_\mathbb{K}^2(0)\zeta_\mathbb{K}^2(2)}{\pi^{3d}}
			\left(\alpha^2-\beta^2
			\right).\label{ppz27}
		\end{align}
		Finally, combining the limits, \eqref{ppz26} and \eqref{ppz27} in \eqref{main m=0}, prove the required result.
	\end{proof}

	\textbf{Acknowledgements:}  The author sincerely thanks Professor Rahul Kumar for suggesting this problem and for his helpful suggestions and guidance throughout this work. The author acknowledges the support of   CSIR for his PhD fellowship.

	\textbf{AI Declaration:} We have not used AI other than taking help in exposition of paper. This is the work of the author.


\begin{thebibliography}{00}
		
		
		
		
%
		
		
		%
%
%
		\bibitem{apostal}
		T.~M.~Apostol,  \emph{Introduction to analytic number theory}, Springer Science \& Business Media, 2013.
		
		\bibitem{bgk}
		S.~Banerjee, R.~Gupta, and R.~Kumar,
		\emph{A note on odd zeta values over any number field and Extended Eisenstein series},
		J. Math. Anal. Appl. \textbf{531} (2024), Article 127883.
		
		\bibitem{bansalMaji}
		D.~R.~ Bansal and B.~ Maji, \emph{A number field analogue of Ramanujan's identity for $\zeta(2m+1)$}, 	J. Math. Anal. Appl. \textbf{550} (2025), Article 129538.
		
%
		\bibitem{berndt nb}
		B.~C.~Berndt, \emph{Ramanujan's Notebooks, Part II}, Springer-Verlag, New York, 1989.
		
%
		
%
		\bibitem{copson}
		E.~T.~Copson, \emph{Theory of Functions of a Complex Variable}, Oxford University Press, Oxford, 1935.
		
		\bibitem{dixitsurvey}
		A.~Dixit, \emph{Recent developments pertaining to Ramanujan's formula for odd zeta values}, Expositiones Mathematicae 42 (5) (2024), 125602.
		
		
		
		\bibitem{dixitgupta2}
		A.~Dixit and R.~Gupta,
		\emph{On squares of odd zeta values and analogues of Eisenstein series},
		Adv. Appl. Math.	\textbf{110} (2019), 86--119.
		
		\bibitem{erd}
		A. Erdelyi, W. Magnus, F. Oberhettinger, and F. G. Tricomi,
		\textit{Higher Transcendental Functions}, Vol.~1,
		Zentralblatt MATH, New York, 1953.
		
%
%
		\bibitem{Hashimoto2004}
		Y.~Hashimoto, Y.~Iijima, N.~Kurokawa, and M.~Wakayama, \emph{Euler's constants for the Selberg and the Dedekind zeta functions}, Bull. Belg. Math. Soc. Simon Stevin \textbf{11} (2004), no.~4, 493--516.
		
		\bibitem{app}
		P.~Kirschenh{o}fer and H.~Prodinger, \emph{On some applications of formulae of Ramanujan in the analysis of algorithms}, Mathematika, \textbf{38} (1991), no.~1, 14--33.
		
		\bibitem{klingen}
		H.~Klingen, \emph{Uber die Werte der Dedekindschen Zetafunktionen},
		Math. Ann. \textbf{145} (1962), 265--272.
		\bibitem{koshlyakov1}
		N.~S. Koshlyakov,
		\newblock \emph{On {V}oronoi's sum formula},
		\newblock {\em Mess. {M}ath.}, \textbf{58} (1929), 30--32.
		
%
		
		\bibitem{slang}
		S. Lang, \textit{Algebraic Number Theory}, Addison-Wesley, Reading, MA, 1970.	
		
%
		\bibitem{IMT}
		F.~Oberhettinger, \textit{Tables of Mellin Transforms}, Springer-Verlag, New York, 1974.
		\bibitem{nist}
		F.~W.~J.~Olver, D.~W.~Lozier, R.~F.~Boisvert, C.~W.~Clark (eds.), \emph{NIST Handbook of Mathematical Functions} Cambridge University Press, Cambridge (2010).
		
%
		
		\bibitem{siegel}
		C.~L.~Siegel, \emph{Berechnung von Zetafunktionen an ganzzahligen Stellen},
		Nachr.~Akad.~Wiss.~G$\ddot{o}$tt., \textbf{10}, 87--102 (1969).
		
		\bibitem{temme}
		N.~M.~Temme, \emph{Special Functions: An Introduction to the Classical Functions of Mathematical Physics}, Wiley--Interscience Publication, New York(1996).
		
%
		
		
		\bibitem{watson-1944a}
		G.~N.~Watson, \emph{A Treatise on the Theory of Bessel Functions}, second ed., Cambridge University Press, London, 1944.
		
%
		
		\bibitem{zagier1}
		D.~Zagier, \emph{Hyperbolic manifolds and special values of Dedekind zeta-functions},
		Invent. Math. \textbf{83} (1986), 285--301.
		
	\end{thebibliography}
\end{document}